\documentclass[11pt]{amsart}

\usepackage{amssymb,amsmath,amsthm}

\usepackage[all]{xy}
\usepackage{graphicx} 

\let\iflabels=\iffalse

\let\ifindexindication=\iflabels
\let\iftxfonts=\iftrue
\let\ifhyperref=\iftrue
\let\ifcom=\iffalse

\makeatletter
\@ifundefined{iflabels}{}{%
\iflabels
\usepackage[notcite,notref]{showkeys}
\fi}

\@ifundefined{iftxfonts}{\usepackage[varg]{txfonts}}{%
\iftxfonts
\usepackage[varg]{txfonts}
\fi}

\makeatletter
\@ifundefined{version}{\def\version{}}{}
\@ifundefined{flnm}{}{%
\def\@oddfoot{\rm{\footnotesize{File name
\tt\flnm\version.tex}\quad\today\hfil\thepage}}
\let\@evenfoot\@oddfoot \addtolength{\textheight}{-.4cm}
\addtolength{\footskip}{.4cm}
}
\makeatother

\ifhyperref
  \usepackage[colorlinks,breaklinks,pdfpagelabels,hypertexnames=false]{hyperref}
\else
  \newcommand\texorpdfstring[2]{#1}
\fi

\def\be#1\ee{\begin{equation}#1\end{equation}}
\def\bad#1\ead{\be\begin{aligned}#1\end{aligned}\ee}
\def\badl#1#2\eadl{\be\label{#1}\begin{aligned}#2\end{aligned}\ee}

\numberwithin{equation}{section}
\numberwithin{table}{section}
\numberwithin{figure}{section}

\newtheorem{thm}{Theorem}[section]
\newtheorem{prop}[thm]{Proposition}

\newtheorem{lem}[thm]{Lemma}

\theoremstyle{definition}
\newtheorem{defn}[thm]{Definition}

\numberwithin{equation}{section}

\usepackage{multicol}
\makeatletter
\@ifundefined{ifindexindication}{\let\ifindexindication=\iffalse}{}
\ifindexindication
 \newcommand\indexindication[2]
 {\raisebox{1.6ex}{\makebox[0cm][#2]{\tiny #1}}}
 \newcommand\il[2]{\label{i-#1}\indexindication{#2}{l}}
 \newcommand\ir[2]{\indexindication{$#2$}{r}}
\else
 \newcommand\il[2]{\label{i-#1}}
 \newcommand\ir[2]{}
\fi
\makeatother

\usepackage{color}
\definecolor{blue}{rgb}{0,0,1}
\definecolor{red}{rgb}{1,0,0}
\definecolor{green}{rgb}{0,.6,.2}
\definecolor{purple}{rgb}{1,0,1}
\definecolor{brown}{rgb}{.59,.29,0}

\long\def\red#1\endred{{\color{red}#1}}
\long\def\blue#1\endblue{{\color{blue}#1}}
\long\def\purple#1\endpurple{{\color{purple} #1}}
\long\def\green#1\endgreen{{\color{green}#1}}
\long\def\brown#1\endbrown{{\color{brown}#1}}

\newcommand\CC{\mathbb{C}}
\newcommand\DD{\mathbb{D}}
\newcommand\HH{\mathbb{H}}
\newcommand\OO{\mathbb{O}}

\newcommand\RR{\mathbb{R}}

\newcommand\ZZ{\mathbb{Z}}

\newcommand\al{\alpha}

\newcommand\bt{\beta}
\newcommand\Gm{\Gamma}
\newcommand\gm{\gamma}

\newcommand\dt{\delta}
\newcommand\e{\varepsilon}
\newcommand\z{{\zeta}}

\newcommand\Th{\Theta}
\renewcommand\th{\vartheta}

\newcommand\x{\xi}
\renewcommand\r{\rho}

\newcommand\Ph{\Phi}

\newcommand\Ps{\Psi}
\newcommand\ps{\psi}

\newcommand\om{\omega}

\newcommand\diag{\mathrm{diag}}
\newcommand\SL{{\mathrm{SL}}}
\newcommand\PSL{{\mathrm{PSL}}}
\newcommand\GL{{\mathrm{GL}}}

\newcommand\SU{{\mathrm{SU}}}

\newcommand\SO{{\mathrm{SO}}}
\newcommand\PSO{{\mathrm{PSO}}}
\renewcommand\O{{\mathrm{O}}}
\newcommand\Spin{{\mathrm{Spin}}}
\newcommand\U{{\mathrm{U}}}
\newcommand\Sp{{\mathrm{Sp}}}

\newcommand\am{\mathrm{a}}
\newcommand\km{\mathrm{k}}

\newcommand\adj{\mathrm{Ad}}
\newcommand\cll{{}^{\mathrm{c}\!}}

\newcommand\as{\mathrm{a}}
\newcommand\ds{\mathrm{d}}

\let\uhp\hp
\newcommand\proj[1]{\mathbb{P}^1_{\!#1}}
\newcommand\projj[2]{\mathbb{P}^{#1}_{\!#2}}
\newcommand\Ln{\mathcal{L}}
\newcommand\Pt{\mathcal{P}}
\newcommand\inft{{\pmb\infty}}
\newcommand\orgn{{\mathbf{e}}}
\newcommand\coll{\mathsf{Coll}}

\newcommand\sy[1]{S_{\!#1}}
\newcommand\hsy[1]{\hat S_{\!#1}}
\newcommand\sphm[1]{{\mathbf S}_{#1}}
\newcommand\B{{ B}}
\newcommand\tr{\mathrm{Tr}}
\newcommand\hyp{\mathcal{H}}
\newcommand\hypP{\hyp^P}
\newcommand\hypL{\hyp^L}

\newcommand\cop{c_P}
\newcommand\col{c_L}
\newcommand\pr{\mathrm{pr}}

\newcommand\cj{{\mathsf{C}}}

\newcommand\rr{{\mathbf r}}
\newcommand\Lie{\mathrm{Lie}}

\newcommand\res{\mathrm{Res}}
\newcommand\zres{\mathrm{ZRes}}

\let\setminus=\smallsetminus

\newcommand\intitle[1]{\texorpdfstring{$#1$}{}}

\usepackage[backend=biber,style=alphabetic,sorting=nyt,
  maxbibnames=4]{biblatex} 
  
\begin{document}

\title[Rank one symmetric spaces]{Extension of rank one symmetric
spaces}
\author{Roelof Bruggeman}
\address{Mathematisch Instituut, Universiteit Utrecht, Postbus 80010,
3508 TA Utrecht, Nederland}
\email{r.w.bruggeman@uu.nl}

\author{YoungJu Choie}
\address{Department of Mathematics and PMI, Postech, Pohang, Korea
37673}
\email{yjc@postech.ac.kr}

\author{Roberto Miatello}
\address{FAMAF-CIEM, Universidad Nacional de C\'or\-do\-ba,
C\'or\-do\-ba~5000, Argentina}
\email{miatellorj@gmail.com}

\begin{abstract}
In \cite[\S7.1]{ccro2} 
an extension of a symmetric space of rank one is
defined as a tool for the definition of boundary germs. The extension
embeds the symmetric space into a compact manifold of the same
dimension, by gluing two copies of the symmetric space along their
boundaries. The action of the connected component of unity in the group of isometries of the symmetric
space extends naturally to this extension.

This extension generalizes the inclusion of the complex upper half-plane
$\mathfrak{H}$, the symmetric space associated to
$\mathrm{SL}_2(\mathbb{R})$, in the Riemann sphere
$\mathbb{P}^1_{\mathbb{C}}$. In turn, the Riemann sphere can be
considered as the boundary of the symmetric space associated to
$\mathrm{SL}_2(\mathbb{C})$.

In this paper we give explicit realizations of the extensions $\hat S$ of
the symmetric spaces $S$ of rank one in terms of their sphere models.
This model realizes $\hat S$ as a $\ds$-dimensional sphere in some
$\RR^{\ds+1}$ , provided with an action of the Lie group
$\mathrm{Iso}(S)$, with $S$ realized as an open hemisphere. We give an
inclusion scheme for all symmetric spaces of rank one, and we show that
only in the case of orthogonal symmetric spaces the extension $\hat S$
is isomorphic to the boundary of the next higher orthogonal symmetric
space.

To bring $F_{4(-20)}$ into the inclusion scheme we use the geometrical
approach of {\sc Tits}, Acad.\ Roy.\ Belgique, Bull.\ Cl. Sci. {\bf 39}
(1953). This approach works also for the symmetric spaces of
$\SO_o(2,1)$, $\SU(2,1)$ and $\Sp(2,1)$, and gives an alternative
approach to the inclusion scheme for these spaces.
\end{abstract}



\maketitle

\section{Introduction} This note considers non-compact symmetric spaces
of real rank one, realized as open balls in some $\RR^\ds$. We
explicitly describe inclusion relations between these spaces, and
consider the extensions that were useful in our joint paper
\cite{ccro2} with Anke Pohl.

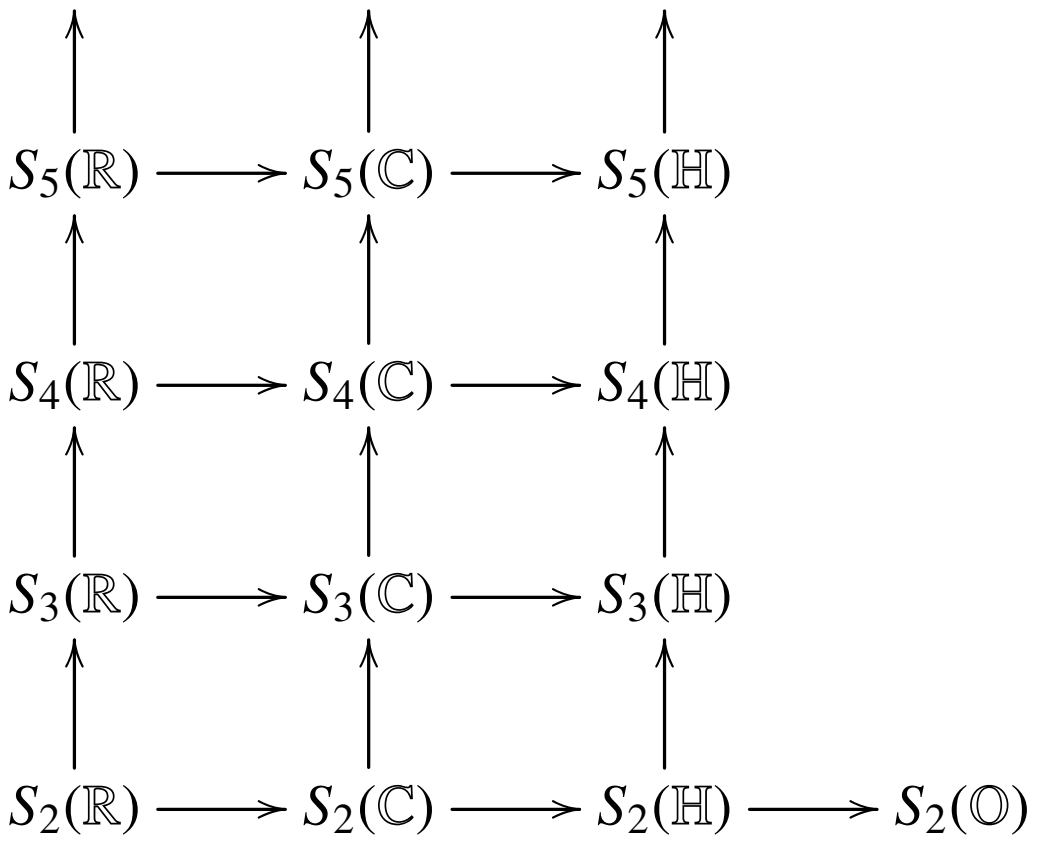
\begin{figure}[ht]
\[\xymatrix{{} & {} & {} \\
\sy 5(\RR) \ar[r] \ar[u]
& \sy 5(\CC)\ar[r] \ar[u]
&\sy 5(\HH) \ar[u]\\
\sy 4(\RR) \ar[r] \ar[u]
& \sy 4(\CC)\ar[r] \ar[u]
&\sy 4(\HH) \ar[u]\\
\sy 3(\RR) \ar[r] \ar[u]
& \sy 3(\CC)\ar[r] \ar[u]
&\sy 3(\HH) \ar[u]\\
\sy 2(\RR) \ar[r] \ar[u]
& \sy 2(\CC)\ar[r] \ar[u]
&\sy 2(\HH) \ar[u] \ar[r]
& \sy 2 (\OO)
}\]
\caption{Inclusions of rank one symmetric spaces.}\label{fig-symsp}
\end{figure}

The classification of non-compact symmetric spaces of real rank one is
known to consist of three infinite series and an exceptional space. The
elements of each of the series are parametrized by $r\in \ZZ_{\geq2}$.
The series themselves are parametrized by the real division algebras
$\RR$, $\CC$, $\HH$
(quaternions). The exceptional case, with $r=2$, corresponds to the
octonions $\OO$. Figure~\ref{fig-symsp} shows the resulting scheme.

  In the \il{clc}{classical case}\emph{classical cases} $\DD=\RR$,
  $\CC$, or $\HH$ in this diagram, the symmetric space can be realized as
the quotient of matrix groups $\sy r(\DD) = G_r(\DD)/K_r(\DD)$, with
$G_r(\RR) = \SO_o(r,1)$, $G_r(\CC) = \SU(r,1)$, and
$G_r(\HH) = \Sp(r,1)$. The group $K_r(\DD)$ is a maximal compact
subgroup of $G_r(\DD)$. Inclusions of these matrix groups lead to
inclusions of the corresponding symmetric spaces.

The exceptional space is a quotient as well, of the exceptional Lie
group $F_{4(-20)}$ by a maximal compact subgroup. The realization of
$\sy 2(\OO)$ is more complicated than the realization by quotients of
matrix groups in the classical cases.
\smallskip

  The first result in this paper establishes the scheme in
Figure~\ref{fig-symsp} as an inclusion scheme of analytic manifolds
with equivariant group actions, including an arrow
$\sy 2(\HH)\rightarrow\sy 2(\OO)$ for the exceptional symmetric space
of rank one.

A given symmetric space $S$ does not completely determine $G$ and $K$ in the description $S\cong G/K$.  
If $S' = G'/K'\rightarrow S= G/K$ is injective, there is not necessarily
 a  homomorphism   $G'\rightarrow G$. 

\begin{thm}\label{thm-scheme}
Let $S' \rightarrow S$ denote any of the arrows in
Figure~\ref{fig-symsp}.
\begin{enumerate}
\item[i)] There are choices of injective analytic maps
$S' \rightarrow S$ such that the diagram in Figure~\ref{fig-symsp} is
commutative.
\item[ii)] For each of these injections we can choose representations
$S'=G'/K'$ and $S=G/K$, with Lie groups $G'$ and $G$ with maximal
compact subgroups $K'$ and $K$, such that there is a homomorphism
$G'\rightarrow G$ for which the injection $S'\rightarrow S$ is
$G'$-equivariant.
\end{enumerate}
\end{thm}
This is proved in \S\ref{prf-clc} in the classical cases
($\DD=\RR$, $\CC$ or $\HH$). In these cases we already indicated a
uniform choice of representations $\sy r (\DD) = G_r(\DD)/K_r(\DD)$ .
The proof in \S\ref{sect-inj} concerning the remaining map
$\sy 2(\HH)\rightarrow\sy 2(\OO)$ uses the construction of Tits
\cite{Tits53} of the group $F_{4(-20)}$ by geometric methods.

For a given division algebra $\DD$ and parameter $r$, we use the
\il{bm}{ball model} \emph{ball model}\il{Bm}{$\B_r(\DD)$}
\be \B_r(\DD) = \bigl\{(\xi_0,\ldots,\xi_{r-1}) \in \DD^r \;:\;
\sum_{j=0}^{r-1} |\xi_j|^2 <1 \bigr\}\,,\ee
which is isomorphic to the unit ball in $\RR^{r\dim\DD}$. In the
classical cases, we can write elements of $G_r(\DD)$ in $(r,1)$ block
form and use the action by fractional linear transformations
\be \begin{pmatrix}A&b\\c&d\end{pmatrix}: \xi \mapsto (A\xi+b)\,
(c\xi+d)^{-1}\ee
to see that the ball model is a realization of $\sy r (\DD)$. See
Section~\ref{sect-bmclc}.

In the exceptional case we follow the geometrical method of Tits
\cite{Tits53}, and describe $G_2(\OO)$ as a group of `collineations' in
$B_2(\OO)$. This group is a realization of $F_{4(-20)}$. This approach
can also be applied to $\sy 2(\DD)$ for $\DD=\RR$, $\CC$, or $\HH$.
This requires going through several steps in \cite{Tits53}. In this way
we establish the statements in Theorem~\ref{thm-scheme} for the
inclusion $\sy 2(\HH) \rightarrow\sy2(\OO)$ as well. See Sections
\ref{sect-hyppl} and~\ref{sect-inj}.\smallskip

Symmetric spaces have a rich structure, with a Riemannian form on the
tangent space, geodesics, a distance function, and the group of
isometries. The discussion in this note concerns the symmetric spaces
$S$ as real manifolds with action of a group $G$ such that $S=G/K$ for
a maximal compact subgroup $K$ of $G$. Other aspects of the structure
of symmetric spaces do not enter the discussion.\medskip

In \cite{ccro2}, jointly with Anke Pohl, we considered for non-compact
symmetric spaces $S$ of rank one and suitable discrete subgroups
$\Gm\subset   G  $ the relation between analytic cusp forms on
$\Gm\backslash S$ and parabolic cohomology groups
$H^{\ds-1}_{\mathrm{par}}\bigl( \Gm; V\bigr)$ for certain $\Gm$-modules
$V$, with $\ds=\dim_\RR S$. We avoided as far as possible to use the
classification, and tried to apply concepts and results valid for all
non-compact symmetric spaces of rank one. The initial motivation for
this note was the wish to describe explicit realizations of the
extensions $\hat S $ of the symmetric spaces $S$ of rank one.

In \cite{ccro2} we needed to make the transition from analytic vectors
in principal series representations to analytic boundary germs, defined
in \cite[Definition 8.1]{ccro2}. To handle this transition in the case
of $\uhp \cong \sy 2(\RR)$ it is natural to formulate it in terms of
functions on a neighborhood of $\proj\RR$ in $\proj \CC$. See for
instance \cite[\S5.2]{BLZ13}. For general symmetric spaces $S$ of rank
one it is convenient to define $\hat S$ as a generalization of
$\proj\CC$. See the further discussion in Section~\ref{sect-ext} of
this note, and \cite[\S7.1]{ccro2}.

In Section~\ref{sect-sphm} we consider the sphere model
\be \label{def-sphm}\sphm r (\DD) = \bigl\{ (\xi,\tau) \in \DD^r\times
\RR\;:\; \|\xi\|^2+\tau^2 =1\bigr\}\,, \ee
with \il{||.||}{$\|\cdot\|$}$\|\xi\|^2 = \sum_j|\xi_j|^2$,
and prove the following theorem, which gives an explicit and uniform
realization of the extension.
\begin{thm}\label{thm-ext}Let $r\geq 2$ and $\DD=\RR$, $\CC$, or $\HH$,
or let $r=2$ and $\DD=\OO$. Let $\sy r(\DD) \cong G/K$ with $K$ maximal
compact in~$G$.

The group $  G  $ acts on the compact manifold $\sphm r(\DD)$ by
analytic transformations and $\sphm r(\DD)$ is isomorphic to the
extension $\hsy r (\DD)$ of $\sy r(\DD)$.
\end{thm}

This theorem is a direct consequence of Proposition~\ref{prop-sphm}.

The extension $\hsy r(\DD)$ of the symmetric space $\sy r(\DD)$ is not a
compactification of $\sy r(\DD)$ in the usual sense: a compact set
containing $\sy r(\DD)$ as an open dense set. Compactifications of
symmetric spaces have been considered in much greater generality. See
for instance Guivarc'h, Ji and Taylor \cite{GJT}, and Borel and Ji
\cite{BJ06}. The extension $\hsy r(\DD)$ contains a compactification of
each of the two copies of $\sy r(\DD)$. In the sphere model
$\sphm r(\DD)$ these compactifications are given by the conditions
$\tau\geq 0$ and $\tau\leq 0$.

The extension discussed here provides a convenient geometric setting for
the sheaf of analytic boundary germs on $\partial \B_r(\DD) $.
These boundary germs have been an important concept in the study of
cohomology classes associated to cusp forms.
\smallskip

The example $\uhp \subset \proj\CC$ was leading in the definition of the
extension $\hsy r(\DD) \supset \sy r (\DD)$. We use that
\begin{align*} \uhp &\cong \SL_2(\RR) /\SO(2)\cong
\SO_o(2,1)/\SO(2)\,,\\
\sy 3 (\RR) &\cong \SO_o(3,1) / \SO(3) \cong \SL_2(\CC)
/\SU(2)\,.\end{align*}
Further, $\proj \CC \cong \partial \sy 3 ( \RR)$, and the action by
fractional linear transformations of $\SL_2(\RR)$ on $\proj\CC$ is the
restriction of the action of $\SL_2(\CC)$.

This example raises the question whether $\hsy r(\DD)$ is related to
$\partial \sy{r+1}(\DD)$ for $\DD=\RR$, $\CC$, or $\HH$. With
$\as=\dim_\RR\DD$, the extension $\hsy r (\DD)$ is an $(r\as)$-sphere
in $\RR^{r\as+1}$, and $\partial \sy{r+1}(\DD)$ is an
$((r+1)\as-1)$-sphere in $\RR^{(r+1)\as}$. So an injection
$\hsy r(\DD) \rightarrow \partial \sy{r+1}(\DD)$ is possible as an
embedding of analytic manifolds.

In the orthogonal cases, this embedding is in fact an equality; in the
cases $\DD=\CC$ and $\DD=\HH$ it is only an injection. This follows
from the fact that $\sphm r(\DD) $ is a sphere in $ \DD^r\times \RR$,
and $\partial\sy{r+1}(\DD) $ is a sphere in $ \DD^{r+1}$.

In all relevant cases ($\DD\neq \OO$), the group $G_r(\DD)$ acts on the
extension $\hsy r(\DD) \cong \sphm r(\DD)$. This group also acts  on 
$\partial \sy{r+1}(\DD)$ via the injective homomorphism
\be \label{psrf} G_r(\DD) \rightarrow G_{r+1}(\DD):\begin{pmatrix}
A&b\\c&d\end{pmatrix}\mapsto
\begin{pmatrix}A&0&b\\0&1&0\\c&0&d\end{pmatrix}\,,\ee
and the action of $G_{r+1}(\DD)$ on $\sy{r+1}(\DD)$. A dichotomy arises
between the orthogonal cases and the other cases:

\begin{thm}\label{thm-SOe}{\rm Embedding of extension. }Let
$r\in \ZZ_{\geq 2}$, and let $\DD=\RR$, $\CC$, or $\HH$.

The injection $\sphm r(\DD) \rightarrow \partial B_{r+1}(\DD)$
is equivariant for the actions of $G_r(\DD)$ on $\sphm r(\DD)$ and on
$\partial B_{r+1}(\DD)$, if and only if $\DD=\RR$.
\end{thm}

Proof in \S\ref{sect-SOe}. \smallskip

\subsection{Organization of the paper}In Section~\ref{sect-class} we
recall the classification of the symmetric spaces that we study, and
prove the part of Theorem~\ref{thm-scheme} concerning the classical
groups. Section~\ref{sect-bmclc} gives the ball model for the classical
groups as the unit ball in $\DD^r$ for $\DD=\RR$, $\CC$ or $\HH$, and
the action by fractional linear transformations.

Section~\ref{sect-hyppl} discusses the exceptional case by the method of
Tits \cite{Tits53}. Tits identifies $F_{4(-20)}$ as a group of
collineations of the hyperbolic plane over the algebra $\OO$ of
octonions. It turns out that the hyperbolic plane over $\OO$ leads to
the same description of $\sy 2(\OO)$ as the unit ball in $\OO^2$.
Interesting is that the same approach can be applied to $\sy 2(\DD)$
with $\DD=\RR$, $\CC$ or $\HH$, giving an alternative approach in these
cases. For our proof of the case $\sy 2(\HH)\rightarrow \sy 2(\OO)$ in
Theorem~\ref{thm-scheme} we need the alternative approach both for
$\HH$ and for $\OO$.

In Section~\ref{sect-inj} we complete the proof of
Theorem~\ref{thm-scheme} by discussing the inclusion
$\sy 2(\HH) \rightarrow\sy 2(\OO)$. We use the fact that the approach
of Tits can be applied to the quaternions as well as to the octonions.

Section~\ref{sect-ext} summarizes the construction of the extension. In
Section~\ref{sect-sphm} we discuss the sphere model of the extension,
which works analogously for all cases. We also consider the inclusion
of the extension in the boundary of larger symmetric spaces. In this
  way we finish the proofs of Theorems \ref{thm-ext} and~\ref{thm-SOe}.

\subsection{Acknowledgments}YJC was partially supported by the grant
RS-NR068858.

\subsubsection*{Statements}We did not use artificial intelligence in the writing of this paper. On behalf of all authors, the corresponding author states that there is no conflict of interests.


\section{ Classification }\label{sect-class} The classification of
simple root systems and the real forms of the associated simple Lie
algebras
(see \cite[Ch. IV, \S4]{BourbLie} and \cite[Ch. IX, \S 4, Table
II]{Helg}) leads to the classification of non-compact symmetric spaces
of real rank one used in Figure~\ref{fig-symsp} in the introduction.

\subsection{Non-compact symmetric spaces of rank one} In this note we
consider non-compact symmetric spaces \il{symsp}{symmetric space} as
analytic manifolds that are isomorphic to quotients $G/K$ where $G$ is
a non-compact connected  reductive  Lie group and $K$
is a maximal compact subgroup of $G$. The restriction to rank one means
that we require that in the Iwasawa decompositions $G=NAK$ the torus
$A$ is isomorphic to $\RR^\ast_{>0}$.

A given symmetric space does not determine the pair $(G,K)$ up to
isomorphism. For instance the complex upper half-plane $\uhp$
\il{uhp1}{$\uhp$} is a symmetric space represented as
$\SL_2(\RR)/ \SO(2)$,  as $\PSL_2(\RR)/ \PSO(2)$, or even as
$\GL_2^+(\RR)/\left(Z\, \SO(2)\right)$, where the superscript $+$
denotes a positive determinant, and where $Z$ is the group of non-zero
multiples of the unit matrix.

For a given pair $(G,K)$ representing the symmetric space $S$, the pair
$\left( G/Z,K/Z\right)$, where $Z$ is the center of $G$, represents~$S$
as well.  If the Lie algebra of $G$ is simple, then the 
 group $G/Z$ is determined by $S$ up to isomorphism. We
denote $\adj(G)=G/Z$ and $\adj(K)=K/Z$. The group $\adj(G)$ can be
faithfully represented by the connected subgroup of the automorphisms
of the Lie algebra $\Lie(G) = \Lie(\adj (G))$. The group $\adj (G)$ is
isomorphic to the connected component of the unit element in the group
of isometries of~$S$. The group $\adj (G)$ is the group called $G$
in~\cite{ccro2}, and is convenient if one wants to discuss all rank one
symmetric spaces uniformly. To do this, one may use H-groups, studied
by Cowling, Dooley, Kor\'anyi and Ricci \cite{CDKR1}, \cite{CDKR2}.
This is the approach followed by Pohl in \cite{Po10}.

In the example of $\uhp$ we have $\adj(G) =  \PSL_2(\RR)$, and the use
of $\SL_2(\RR)$ may be more convenient. In this example we can also use
$\uhp = \GL_2^+(\RR) / \bigl(Z\,\SO(2)\bigr)$ where $\GL_2^+(\RR)$ is
the subgroup of $\GL_2(\RR)$ with positive determinant, and
$Z = \RR_{>0}^\ast\, I_2$.

More generally, we may use an exact sequence
\be 1 \rightarrow Z \rightarrow H \stackrel p \rightarrow G \rightarrow
1\,,\ee
where $G$ is a non-compact connected reductive Lie group of rank one,
and $H$ is a connected Lie group and $Z$ is central in $H$. Then the
quotient $H /\bigl( Z\, p^{-1}(K)\bigr)$, with $K$ maximal compact in
$G$, represents the same symmetric space as $G/K$. The group
$Z\, p^{-1}(K)$ may be non-compact.

\subsubsection{Injective maps between symmetric
spaces}\label{sect-injmh}
Suppose that $h: S'\rightarrow S$ is an injective analytic map between
the symmetric spaces $S'$ and~$S$, and let $S$ be represented by $G/K$.
From $G$ we can construct a group of transformations of $S'$.

We start with the following subgroups:\il{Resh}{$\res_h(g)$}
\il{zresh}{$\zres_h(G)$}
\badl{GQ} \res_h(G)&= \bigl\{ g\in G\;:\; g\, h(S') = h(S') \bigr\}\,,\\
\zres_h(G)&= \bigl\{ g\in G\;:\; g\,x = x \text{ for all }x\in
h(S')\bigr\}\subset \res_h(G)\,.
\eadl
The group $\zres_h(G)$ is normal in $\res_h(G)$. For given
$k\in \zres_h(G)$ we get for all $g\in \res_h(G)$ and all $x\in h(S')$
\[ gkg^{-1}\, x = gk(g^{-1} \,x) = g (g^{-1} \, x) = x\,,\]
and hence $gkg^{-1}\in \zres_h(G)$.

  The quotient $\res_h(G)
\bigm /\zres_h(G)$ in the exact sequence
\be \label{resseq} 1 \rightarrow \zres_h(G)\rightarrow \res_h(G)
\rightarrow \res_h(G)
\bigm /\zres_h(G) \rightarrow 1\ee
is a group of transformations of $S'$. Applied to the injections in
Figure~\ref{fig-symsp} we will see that $\res_h(G)$ contains a
connected group $G'$ with maximal compact subgroup $K'$ such that
$G'/K'$ represents~$S'$. See Proposition~\ref{prop-res} and
\S\ref{sect-cpf}.

\subsection{Division algebras}\label{sect-dal}We work with the following
inclusions of the \il{divalg}{division algebra}normed division algebras
over~$\RR$\il{e()}{$e(j)$}\il{quat}{$\HH$}\il{oct}{$\OO$}
\il{quad}{quaternions}\il{octns}{octonions}
\be \label{dai}\RR=\RR\,e(0)\subset \CC = \sum_{j=0}^1 \RR\, e(j)
\subset \HH = \sum_{j=0}^3 \RR \,e(j) \subset \OO = \sum_{j=0}^7 \RR\,
e(j)
\,,\ee
with basis elements satisfying the multiplication in
Table~\ref{tab-Omult}. The inclusions $\CC \subset \HH \subset \OO$ are
not unique. We use Freudenthal's paper \cite{Freu85} as main reference
for the octonions, and recommend also the paper \cite{Baez02} of Baez.
\begin{table}[ht]
\[
\begin{array}{|c|rrrrrrrr|}\hline
&e(0) & e(1) & e(2) & e(3) & e(4) & e(5) & e(6) & e(7) \\ \hline
e(0) & e(0) & e(1) & e(2) & e(3) & e(4) & e(5) & e(6) & e(7) \\
e(1) & e(1) & -e(0) & e(3) & -e(2) & e(5) & -e(4) & -e(7) & e(6) \\
e(2) & e(2) & -e(3) & -e(0) & e(1) & e(6) & e(7) & -e(4) & -e(5) \\
e(3) & e(3) & e(2) & -e(1) & -e(0) & e(7) & -e(6) & e(5) & -e(4) \\
e(4) & e(4) & -e(5) & -e(6) & -e(7) & -e(0) & e(1) & e(2) & e(3) \\
e(5) &e(5) & e(4) & -e(7) & e(6) & -e(1) & -e(0) & -e(3) & e(2) \\
e(6) &e(6) & e(7) & e(4) & -e(5) & -e(2) & e(3) & -e(0) & -e(1) \\
e(7) & e(7) & -e(6) & e(5) & e(4) & -e(3) & -e(2) & e(1) & -e(0)\\
\hline
\end{array}
\]
\caption{ Multiplication table for $\OO$. }\label{tab-Omult}
\end{table}

We use \il{DD}{$\DD$}$\DD$ as general notation for these division
algebras, and put \il{as}{$\as=\dim_\RR \DD$} \il{conj}{conjugation in
$\DD$} \il{cj}{$\bar \al$} $\dim_\RR\DD=\as$. We have conjugation
$x\mapsto \bar x$ in $\DD$, which is $\RR$-linear and is determined by
$\overline{e(0)}=e(0)$, $\overline{e(j)}=-e(j)$ for $1\leq j <\as$. It
satisfies $\overline{xy}=\bar y\bar x$.

By $|x|^2=x\bar x=\bar x x$ we get an \il{abval}{absolute value in
$\DD$}absolute value \il{av}{$|x|$ for $x\in \DD$}$|x|\geq0$, which
gives $\DD$ the standard orthogonal structure of $\RR^\as$. The inverse
of $x\in \DD\setminus\{0\}$ is
$x^{-1} = \bar x |x|^{-2} = |x|^{-2} \bar x$.\il{inv}{inverse in $\DD$}
  We write $\DD = \RR  \oplus \DD_i$, with $\RR$ identified with
$\RR e(0)$ and $\DD_i= \bigoplus_{j=1}^{\as-1}\RR e(j)$. If
$\DD\neq \OO$, the set $\DD\setminus \{0\}$
\il{DDiu}{$\DD_i,\; \DD^\ast_1$} is a multiplicative group, denoted by
$\DD^\ast$. It has the subgroup
$\DD^\ast_1 = \bigl\{ x\in\DD^\ast\;:\; |x|=1\bigr\}$.

When we work with a general normed division algebra $\DD$, $\OO$
included, it is important not to use associativity of the
multiplication. If only two elements $a,b\in\OO$ are involved then we
have \il{altrel}{alternative relations}the \emph{alternative relations}
\be \label{altrel} a(b a) = (a b) a\,,\qquad a^2 b = a(ab)\,, \qquad (b
a) a= b a^2\,, \ee
and similar relations with one of the $a$'s replaced by $\bar a$. This
implies that the $\RR$-subalgebra of $\OO$ generated by any two
octonions always is associative. We also have
\be\label{altaxya} (a x)(ya) = a((xy)a) = (a(xy))a\qquad\text{for }
a,x,y\in \OO\,.\ee
By the alternative relations we can write this as $a(xy)a$. See
\cite[(1.4.3, 6, 7, 10, 12, 15)]{Freu85}.

\subsection{Classical cases}\label{sect-clc}
  The classical cases form the rectangular part of the scheme in
Figure~\ref{fig-symsp}, determined by $r\in \ZZ_{\geq 2}$ and
$\DD=\RR$, $\CC$, or $\HH$. In \cite[Ch. IX, \S 4, Table II]{Helg} we
find representations of $\sy r(\DD)$, in terms of what are often called
\il{clgr}{classical groups}\emph{classical groups}:
\il{SOor1}{$\SO_o(r,1)$} \il{SUr1}{$\SU(r,1)$}
\il{Spr1}{$\Sp(r,1)$}\il{GrDD}{$G_\r(\DD)$}
\il{KrDD}{$K_r(\DD)$}\il{syrDD}{$\sy r(\DD)$}
\badl{GKd} \sy r(\DD) &= G_r(\DD)\bigm/ K_r(\DD)\,,\\
G_r(\RR) &= \bigl\{ g\in \SL_{r+1}(\RR) \;:\; \bar g^t I_{r,1} g =
I_{r,1}\bigr\}_o&& =\SO_o(r,1)\,, \\
G_r(\CC) &= \bigl\{ g\in \SL_{r+1}(\CC) \;:\; \bar g^t I_{r,1} g =
I_{r,1}\bigr\}&& =\SU(r,1)\,, \\
G_r(\HH) &= \bigl\{ g\in \GL_{r+1}(\HH) \;:\; \bar g^t I_{r,1} g =
I_{r,1}\bigr\}&& =\Sp(r,1)\,, \\
K_r(\DD) &= \bigl\{ k \in G_r(\DD)\;:\; \bar k^t k = I_{r+1}\bigr\}\,,
\eadl
where the diagonal matrix
\il{Ir1}{$I_{r,1}$}$I_{r,1}= \diag(1,\ldots,1,-1)$ has size $r+1$, and
$I_n$ is the unit matrix of size~$n$. (For uniformity we have used
complex conjugation in the definition of $G_r(\RR)$.)
The subscript \il{o}{subscript $o$}$o$ means taking the connected
component of the unit element; it is relevant only if $\DD=\RR$. We
have
\be\label{Kdc} K_r(\DD) = \left\{ \begin{pmatrix}U&0\\0&u\end{pmatrix}
\right\}\quad \text{ with }\quad
\begin{array}{c|cc}
\DD& U & u\\ \hline
\RR &\in\SO(r)&1\\ \hline
\CC & \in \U(r) &\in \U(1)\\
&\multicolumn{2}{|c}{\det(U) \det(u) = 1}\\ \hline
\HH&\in \Sp(r)&\in \Sp(1) \\
\end{array}\ee
  The groups $K_r(\DD)$ are maximal compact in $G_r(\DD)$.

In the \emph{orthogonal cases} $\DD=\RR$ the centers are trivial, and
$G_r(\RR) \cong \adj (G_r(\RR))$. For low values of $r$ there are
isomorphisms $G_2(\RR) \cong \PSL_2(\RR)$, and
$G_3(\RR) \cong\PSL_2(\CC)$.

The center of $G_r(\DD)$ is non-trivial in the other cases. In the
\emph{unitary cases} $\DD=\CC$, the center $Z\bigl( G_r(\CC) \bigr)$
consists of the multiples of $I_{r+1}$ by an $(r+1)$-th root of unity.
The center of $G_r(\HH)$ is $\{\pm I_{r+1}\bigr\}$ in the
\emph{symplectic cases} $\DD=\HH$.

\subsection{Proof of Theorem~\ref{thm-scheme}, classical
cases}\label{prf-clc}
We have injective Lie group homomorphisms\il{Ps}{$\Ps_r$}
\be \label{Ps}\Ps_r : G_r(\DD) \rightarrow G_{r+1}(\DD) :
\begin{pmatrix} A& b\\ c& d
\end{pmatrix}
\mapsto
\begin{pmatrix} A &0&b\\0&1&0\\
c&0&d \end{pmatrix}\,,\ee
sending a matrix in $(r,1)$ block form to a matrix in $(r,1,1)$ block
form. This inclusion satisfies
$\Ps_r K_r(\DD) = K_{r+1}(\DD)\cap \Ps_r G_r(\DD)$. For the symmetric
spaces $\sy r(\DD) = G_r(\DD)/K_r(\DD)$ the induced inclusions
$\sy r(\DD) \rightarrow \sy{r+1}(\DD)$ are injective, and equivariant
for the action of $G_r(\DD)$.

The definitions in \eqref{GKd} show that the inclusions
$\RR \subset \CC \subset \HH$ induce inclusions of matrix groups
$G_r(\RR) \subset G_r(\CC) \subset G_r(\HH)$ and similarly for the
maximal compact subgroups $K_r(\DD)$. Moreover,
$K_r(\DD_1) = K_r(\DD_2) \cap G_r(\DD_1)$ for $\DD_1\subset \DD_2$.
This gives the horizontal injections in Figure~\ref{fig-symsp} and
their equivariance.

The horizontal injections ($\RR\rightarrow\CC\rightarrow\HH$) and the
vertical injections $(r\rightarrow r+1$) commute, for $G_r(\cdot)$, for
$K_r(\cdot)$ and for $\sy r(\cdot)$.

This establishes the statements in Theorem~\ref{thm-scheme} in the
classical case.


\section{Ball model in the classical cases}\label{sect-bmclc}
In this section we will review that the symmetric spaces $\sy r (\DD)$
with $\DD\neq \OO$ in Figure~\ref{fig-symsp} can be realized in the
open unit ball $B_r(\DD)$ in~$\DD^r$.

\subsection{The group \intitle{G_r(\DD)}}We defined $G_r(\DD)$ and its
subgroup $K_r(\DD)$ in \eqref{GKd}.

For $y>0$ we put\il{amr}{$\am_r(y)$}
\be \label{amdef}
\am_r(y) =\begin{pmatrix}\frac{y+y^{-1}}2&0 & \frac{y-y^{-1}}2\\
0 & I_{r -1} & 0\\
\frac{y-y^{-1}}2 &0 &\frac{y+y^{-1}}2\end{pmatrix}\,. \ee
This matrix is in $\SO_o(r,1)$, and by the inclusions
$\RR\subset\CC\subset\HH$ it can be considered as an element of all
$G_r(\DD)$, $\DD\neq \OO$. We also have
$\Ps_r \am_r(y) = \am_{r+1}(y)$. We define\il{ArDD}{$A_r(\DD)$}
\be A_r(\DD) = \bigl\{ \am_r(y)\;:\; y>0\bigr\}\,.\ee

The group $A_r(\DD)$ chosen in this way occurs in an \il{Iwdcp}{Iwasawa
decomposition}\emph{Iwasawa decomposition}
\be G_r(\DD) = N_r(\DD) A_r(\DD) K_r(\DD)\ee
and in a \il{Cadcp}{Cartan decomposition}\emph{Cartan decomposition}
\be \label{Cadcp} G_r(\DD) = K_r(\DD)\, A_r(\DD)\, K_r(\DD)\,.\ee
We do not need the explicit form of the elements of the unipotent group
\il{NrDD}{$N_r(\DD)$}$N_r(\DD)$; all its elements have $(1,r-1,1)$
block form
\[
\begin{pmatrix}\ast&\ast&\ast\\\ast&I_{r-1}&\ast\\
\ast&\ast&\ast\end{pmatrix}\,.\]

The subgroup \il{MrDD}{$M_r(\DD)$}
\be M_r(\DD) = \bigl\{ k \in K_r(\DD)\;:\; k\text{ commutes with all
}a\in A_r(\DD)\bigr\}\ee
has elements of the form
\be \label{Mdescr} m=\begin{pmatrix} d&0&0\\0&U&0\\0&0&d
\end{pmatrix}\,,\ee
with $d=1$ if $\DD=\RR$, and
\badl{Ud} \left\{ \begin{array}{cccc}
d\in \U(1)\subset \CC^\ast & U\in \U(r-1) & d^2 \det U=1& \text{ if
}\DD=\CC\,,\\
d\in \Sp(1) & U \in \Sp(r-1) &&\text{ if }\DD=\HH\,.\end{array}
\right.
\eadl

\begin{lem}\label{lem-cd}Let $\DD\neq\OO$. \begin{enumerate}
\item[i)] Each element of $G_r(\DD)$, written as
\[ g=\begin{pmatrix}A&b\\c&d\end{pmatrix}\]
in $(r,1)$ block form, satisfies $\|c\| < |d|$, and for $\xi \in \DD^r$
\be \label{cxid}\text{if }\|\xi\|\leq 1\text{, then }|c\xi+d|>0\,.\ee
\item[ii)] For $\DD=\RR$ the element $g\in \SO(r,1)$, written in block
form as in i), is in the connected component of the unit element if and
only if $d>0$.
\end{enumerate}
\end{lem}
\begin{proof}We write $g\in G_r(\DD)$ as $ g = k_1 \am_r(y) k_2$ with
$k_1,k_2 \in K_r(\DD)$ and $y>0$. Then
$\Bigl|\frac{y-y^{-1}}2\Bigr|<\frac{y+y^{-1}}2$.

The matrix $k_j$ has the form $\begin{pmatrix}U_j&0\\0&u_j\end{pmatrix}$
as indicated in \eqref{Kdc}. Then $\am_r(y) k_2$ has lowest row  $(c_1,d_1)$
with $c_1=\Bigl( \frac{y-y^{-1}}2,0,\ldots,0\Bigr)U_2$ and
$d_1=\frac{y+y^{-1}}2\, u_2$.  Hence 
$\|c_1\|  =   \Bigl|\frac{y-y^{-1}}2\Bigr|$, and $|d_1|= \frac{y+y^{-1}}2$, 
which implies $\|c_1\|< |d_1|$.  The matrix $g=k_1 a_r(y)k_2$  has lowest row 
$(c,d)=( u_1 c_1, u_1 d_1)$
with  $|u_1|=1$.  This shows that $\|c\|<|d|$. If
$\xi \in \DD^r$ satisfies $\|\xi\|\leq 1$, then
$|c\xi|\leq\|c\|\;\|\xi\|\leq \|c\|<|d|$. The triangle inequality
gives~\eqref{cxid}.

The group $\SO(r,1)$ has two connected components; see \cite[Lemma 4.4,
Ch IX]{Helg}. Since there are elements in $\SO(r,1)$ for which $d=-1$,
we can characterize the connected components by the sign of $d$.
\end{proof}

\subsection{Action of \intitle{G_r(\DD)}}\label{sect-actGrDb}
The \il{prsp}{projective space}projective space
\il{pjrD}{$\projj r \DD$}$\projj r \DD$ is the quotient
$\left( \DD^{r+1}\setminus\{0\}\right)/\DD^\ast$ where
$\al\in \DD^\ast$ acts by right multiplication
$(\xi_0,\cdots,\xi_r) \mapsto (\xi_0\al,\ldots,\xi_r\al)$. The group
$\GL_{r+1}(\DD)$ acts on $\DD^{r+1}$ by left multiplication of matrices
with $\xi\in \DD^{r+1}$ considered as a column vector. If $\DD=\HH$ it
is important to distinguish left and right multiplication. This induces
an action on $\projj r \DD$. We write representatives of elements of
$\projj r \DD$ as
\il{prv}{$[\xi_0:\xi_1:\cdots: \xi_{r-1}:\eta]=[\xi:\eta]$}
$[\xi:\eta]= [\xi_0:\xi_1:\cdots:\xi_{r-1}:\eta]$. An element
$g\in G_r(\DD) \subset \GL_{r+1}(\DD)$, written as $(r,1)$ block matrix
$\begin{pmatrix} A& b\\ c &d \end{pmatrix}$, acts as
\be g\,[\xi:\eta] = \bigl[A\xi+b \eta:c\xi+d\eta\bigr].\ee
The result is equal to $\bigl[ (A\xi+b \eta)(c\xi+d\eta)^{-1} : 1\bigr]$
if $c\xi+d\eta\neq 0$.

\begin{lem}\label{lem-flt}Let $\DD \neq \OO$. The action of $G_r(\DD)$
by the fractional linear transformations
\be\label{flt} \begin{pmatrix} A& b\\ c&d \end{pmatrix}\xi =
(A\xi+b)\,(c \xi+d)^{-1}\ee
preserves $\B_r(\DD)$. Moreover,
\[\|\xi'\|^2-|\eta'|^2= \|\xi\|^2-|\eta|^2\quad\text{ for }\quad
(\xi',\eta') = (A\xi+b \eta,c\xi+d\eta) \in \DD^r\times\DD\,.\]
\end{lem}
\begin{proof}
The matrix $I_{r,1}$ determines a real-valued hermitian form on
$\DD^{r+1}$:
\be \bigl( \xi,\eta\bigr) \mapsto (\bar\xi,\bar\eta) I_{r,1}
\begin{pmatrix}\xi^t\\
\eta^t\end{pmatrix} = \sum_{j=0}^{r-1} \bar\xi_j \xi_j - \bar \eta \eta
= \|\xi\|^2-|\eta|^2\,.\ee
If $g\in G_r(\DD)$ we have for $(\xi',\eta')^t = g(\xi,\eta)^t$ the
relation
\badl{inv2}\|\xi'\|^2-|\eta'|^2&=
\bigl(\overline{g(\xi,\eta)^t}\bigr)^tI_{r,1} g (\xi,\eta)^t =
(\bar\xi,\bar\eta)\bar g^t I_{r,1} g \begin{pmatrix} \xi^t\\ \eta
\end{pmatrix} \\
& =
(\bar\xi,\bar\eta) I_{r,1} \begin{pmatrix}\xi^t\\\eta \end{pmatrix}
= \|\xi\|^2-|\eta|^2\,,
\eadl
since elements of $G_r(\DD)$ preserve the hermitian form determined by
$I_{r,1}$. This gives the second statement in the lemma.

If we start with $|\eta|^2-\|\xi\|^2>0$, then $|\eta'|^2-\|\xi'\|^2$ has
the same positive value. If
$g=\begin{pmatrix}A& b\\ c &d \end{pmatrix}$, then $\eta'=c\xi+d\eta$
satisfies $\eta'\neq 0$ and the right division in
\[ g \; [ \xi:\eta] =\bigl[ (A\xi+b\eta)\,(c\xi+d\eta)^{-1}:1\bigr] \]
is unproblematic.

By identifying $\DD^r$ with a subspace of $\projj r \DD$, we obtain the
first statement in the lemma.
\end{proof}

\begin{lem}Let $\DD \neq \OO$. The action by fractional linear
transformations described in Lemma~\ref{lem-flt} extends to the
boundary
$\partial \B_r(\DD) = \bigl\{\xi\in \DD^r \;:\; \|\xi\|=1\bigr\}$.
\end{lem}
\begin{proof}For a point $\xi\in \partial \B_r(\DD)$ we try to repeat
the argument in the proof of Lemma~\ref{lem-flt}. Now we have
$|\eta|^2-\|\xi\|^2=0$, and $|\eta'|^2-\|\xi'\|^2=0$ as well. The
question is whether $c\xi+d\eta $ might be zero.

We have $|c\xi| \leq  ||c|| \;\|\xi\|=\|c\|\,|\eta|$. Hence
\[ |d\eta|- |c\xi|\geq |d|\,|\eta| - \|c\|\; |\eta| =
(|d|-\|c\|)|\eta| \,.\]
Lemma~\ref{lem-cd} gives $|d|-\|c\|>0$. If $|\eta|$ were equal to zero,
then $\xi$ would be zero as well, in contradiction to
$(\xi,\eta) \in  \DD^{r+1}\setminus\{0\}$. So $c\xi+d\eta $ cannot be
zero.
\end{proof}

The following result is known in greater generality. We include a proof
for completeness.

\begin{prop}{\rm Ball model. }\label{prop-bmc}Let $\DD\neq \OO$. The
action of $G_r(\DD)$ in \eqref{flt} by fractional linear
transformations identifies $\B_r(\DD)$ with $G_r(\DD)/K_r(\DD)$. This
action, analytically extended to $\partial \B_r(\DD)$, identifies
$\partial \B_r(\DD)$ with the quotient $K_r(\DD)/M_r(\DD)$.
\end{prop}
\begin{proof}For the first realization we have to show that $K_r(\DD)$
is the subgroup of $G_r(\DD) $ that fixes $0\in \B_r(\DD)$, and that
$G_r(\DD) \, 0 = \B_r(\DD)$.

The matrix form $\begin{pmatrix}U&0\\0&u\end{pmatrix}$ of elements of
$K_r(\DD)$ implies that these elements send the representative $[0:1]$
of $0$ to $[0:u]$, which shows that $K_r(\DD)$ keeps $0=[0:1]$ fixed.

Suppose that $g\in G_r(\DD)\setminus K_r(\DD)$ fixes $0$. With the
Cartan decomposition $g=k_1 \am_r(y) k_2$ we obtain
\[\| g \, 0 \| = \bigl\| k_1 \am_r(y) \ 0\bigr\| = \Bigl\| k_1 \bigl[
\tfrac{y-y^{-1}}{y+y^{-1}}:0:\cdots:0:1\bigr] \Bigr\| = \tfrac
{|y-y^{-1}|}{y+y^{-1}} \,. \]
Since $g$ fixes $0$ this implies $y=1$ and we would have $g =k_1k_2 
\in K_r(\DD)$.

The computation implies also that $\|g\,0\|$ attains each value in
$[0,1)$ as $g$ varies through $G_r(\DD)$. Thus, we conclude that
$\B_r(\DD)$ is a realization of $G_r(\DD)/K_r(\DD)$.\smallskip

The description of the matrices in $M_r(\DD)$ in~\eqref{Mdescr} shows
that $M_r(\DD)$ is the subgroup of $K_r(\DD)$ fixing the point
$[1:0:\cdots:0:1]\in \projj r \DD$, corresponding to the point
$(1,0,\ldots,0) \in \partial\B_r(\DD)$. The transitivity of $K_r(\DD)$
on hyperspheres on which $\|\xi\|$ is constant, implies that
$\partial\B_r(\DD)$
represents $K_r(\DD)/M_r(\DD) = \partial \sy r(\DD)$.
\end{proof}

\subsection{Injection of symmetric spaces and associated Lie groups} In
\S\ref{prf-clc} we associated, to injective maps $S'\rightarrow S$ of
symmetric spaces, injective homomorphisms from a group associated to
$S'$ to a group associated to $S$. In the more general context of
\S\ref{sect-injmh} we constructed for a group $G$ acting on $S$ a
subgroup $\res_h(G)\subset G$ that acts on $S'$.

\begin{prop}\label{prop-res}{\rm Injective maps \intitle{\sy r(\DD)
\rightarrow \sy{r+1}(\DD)}}.

Let $\DD=\RR$, $\CC$ or $\HH$. For the injection
$h : \sy r(\DD)\rightarrow\sy{r+1}(\DD)$ associated to $\Ps_r$ in
\S\ref{prf-clc}, we have in the notations of \eqref{GQ} with
$G=G_{r+1}(\DD)$:
\begin{align}
\res_h(G) &\cong
\begin{cases}
G_r(\RR) \rtimes \{\pm 1
\}
\qquad \qquad\text{ if }\DD=\RR \,,\\
\Bigl(G_r(\CC) \times \CC_1^\ast \Bigr)/\bigl\{ \om \in \CC^\ast\;:\;
\om^{ r+ 1 }=1\bigr\}
&\text{ if }\DD=\CC\,,\\
G_r(\HH) \times \HH^\ast_1 \qquad \qquad\text{ if }
\DD=\HH\,;\end{cases}
\displaybreak[0]\\
\zres_h(G) &\cong
\begin{cases} 1 &\text{ if } \DD=\RR\,,\\ 
\{ z\in \CC\;:\;
|z| = 1
\bigr\} 
&\text{ if }\DD=\CC\,,\\
\{\pm 1\}\times \HH_1^\ast &\text{ if }\DD=\HH\,.
\end{cases}
\end{align}
\end{prop}
\begin{proof} We write an element of $G=G_{r+1}(\DD)$ in $(r,1,1)$ block
form. In projective notation the definition of $\res_h(G)$ implies that
$g \,(\xi,0,1) = (\ast,0,\ast)$ for all $\xi\in \B_r(\DD)$. This
implies that $g$ has the form
\[\begin{pmatrix}
\ast&\ast&\ast\\0&\ast&0\\\ast&\ast&\ast\end{pmatrix}\,.\]
The relation $\bar g^t I_{r+1,1} g =  I_{r+1,1}  $ leads, with some
computations, to 
\bad g&=\begin{pmatrix} A & 0 & b\\0&\e&0\\c&0&d\end{pmatrix}\,,\qquad
\e\in \DD^\ast_1, \\
&\text{ and } g'=\begin{pmatrix} A &b\\c&d\end{pmatrix}\text{ satisfies
} \overline{g'}^t I_{r,1} g' = I_{r,1}\,.\ead

Thus we write $g\in \res _h(G)$ uniquely in the form
\be\label{gg'e} g = \Ps_r(g')
\begin{pmatrix}I_{r}&0&0\\0&\e&0\\0&0&1\end{pmatrix}
= \Ps_r(g') \, h_\e = h_\e\, \Ps_r(g')\,.\ee
  The matrices $h_\e$ and $\Ps_r(g')$ commute.

Let $\DD=\HH$. The definition of $\Sp(r,1)$ does not have a determinant
condition. Hence $g'\in \Sp(r,1)= G_r(\HH)$. The diagonal matrices
$h_\e$ form a group isomorphic to $\HH_1^\ast$ by $h_\e\mapsto \e$, and we
get the isomorphism in the proposition. If $g\in \zres_h(G)$, then $g'$
is central in $\Sp(r,1)$, hence of the form $\pm   I_{r+1}  $.

Let $\DD=\CC$. Since $g\in \SU(r+1,1)$ we have
$1= \det g = \det(g') \det(h_\e) = \e\,\det(g')$. So $g'$ might not be in
$\SU(r,1)$. Choose $\rho\in \CC^\ast_1$ such that $\rho^{  r+ 1 }=\e$.
  Then \eqref{gg'e} can be rewritten as
\begin{align} \label{gdes}g &= \Ps_r( g'') \, h_\e'\,,\displaybreak[0]\\
\text{with } g'' &=g'\, \rho I_{r+1}\in \SU(r,1)\,,
\displaybreak[0]\\
\nonumber
h_\e' &= \Ps_r\bigl( \rho^{-1} I_{r+1} ) h_\e = \diag\bigl( \rho^{-1}
I_r,1,\rho^{-1} \bigr)
\, \diag \bigl( I_r,\e,1\bigr) \\
\nonumber
&= \diag\bigl(\rho^{-1}I_r, \rho^{r+1}, \rho^{-1}\bigr)\,.
\end{align}
Now we have $g''\in \SU(r,1)$, and $\Ps_r(g'')$ and $h_\e'$ commute. A
given element $g\in\res_h(G)$ has $r+1$ possible descriptions
\eqref{gdes}. The freedom is determined by the choice of an $(r+1)$-th
root of unity. Hence we have to divide out this group.

If $g\in \zres_h(G)$, then $g''$ is central. We use the freedom to take
$g''$ as the unit element.

Let $\DD=\RR$. Since $g\in \SO_o(r+1,1)$, the determinants
satisfy $ 1=\det g = \e\, \det g'$ with $\e=\pm 1$. 
So $\det g'= \e 
$. Lemma~\ref{lem-cd} implies that the matrix element $d$ is
positive.
\begin{align*} g &= \Ps_r(g'') h_\e' \,,
\displaybreak[0]\\
\text{with } g''&= g' \, \diag\bigl(I_{r-1},\e
,1)\,,\displaybreak[0]\\  h_\e'
&= \Ps_r\bigl(\diag(I_{r-1},\e,1)\bigr) \,
h_{\e} = \diag\bigl( I_{r-1},\e,
1,1\bigr)\diag\bigl( I_r,\e,1\bigr)\\
&= \diag\bigl(I_{r-1},\e,\e,1\bigr)\,.
\end{align*}
Hence $\res_h(G) \cong \SO_o(r,1) \rtimes \{\pm 1\}$, and
$\{\pm 1\}=\RR_1^\ast$. Now $h_\e'$ normalizes the group $
\Ps_r\bigl( \SO_o(r,1) \bigr)$
but does not centralize it.

Suppose that $g\in \zres_h(G)$. Then $g'$ is central in $\O(r,1)$, and
since $d>0$ it is equal to $I_{r+1}$. Then $\e=1$,
$ h_1 =I_{r+2}$, and $g''=I_{r+1}$.
\end{proof}

We leave a similar result for the horizontal injections to the reader.
In~\S\ref{sect-inj} we will handle the more difficult injection
$\sy 2(\HH) \rightarrow \sy 2 (\OO)$.


\section{The octonion case}\label{sect-hyppl}
Square matrices with elements of $\OO$ can be formed, and can even be
multiplied. That does not give Lie groups, by the non-associativity. So
the approach in the previous section cannot be applied in the
exceptional case. Nevertheless, Tits \cite{Tits53}, \cite[\S3]{Tits54},
realizes the exceptional group \il{F4}{$F_{4(-20)}$}$F_{4(-20)}$ as
group of transformations of
\be \label{bmoct}\B_2(\OO) = \bigl\{\xi\in \OO^2\;:\;
\|\xi\|^2<1\bigr\}\,.\ee
See also Valette \cite{Val23}.

One can also realize $F_{4(-20)}$ with use of a Jordan algebra of
$3\times 3$ matrices with coefficients in $\OO$. See Freudenthal
\cite[Satz 4.11]{Freu85}. Takahashi uses this method in \cite{Taka76}.

We follow the geometric approach of Tits. He first defines the
octonionic projective plane and studies collineations in it. The ball
model in \eqref{bmoct} arises as a model of the octonionic hyperbolic
plane contained in the octonionic projective plane. The group of
collineations that preserve $\B_2(\OO)$ is a realization of
$F_{4(-20)}$.

Actually, the method can also be applied to other division algebras. So
we work with a general normed division algebra $\DD$. To include $\OO$
we cannot assume associativity in the general discussion.

\subsection{Projective plane and projective line}The definition of
$\projj 2 \DD$ in \S\ref{sect-bmclc} does not work well for $\DD=\OO$.
Tits uses a `synthetic' definition of $\projj 2 \OO$. Conceptually the
\il{prpl}{projective plane}projective plane
\il{prjD}{$\projj 2 D$}$\projj 2 \DD$ is the compactification of
$\DD^2$ obtained by adding a copy of $\DD$ and a point $(\infty)$.

\begin{defn}\label{def-prpl}Let $\DD=\RR$, $\CC$, $\HH$, or $\OO$. The
projective plane $\projj 2 \DD$ consists of a set of \emph{points}
\il{PtD}{$\Pt_\DD$}$\Pt_\DD$ and a set of \emph{lines} $\Ln_\DD$.
\begin{itemize}\item The set $\Pt_\DD$ consists of
\begin{itemize}
\item \il{fnpts}{finite point}\emph{Finite} points \il{fp}{$(x,y)$
finite point}$(x,y)\in \DD^2$, corresponding to $[x:y:1]$ for
$\DD\neq \OO$.
\item Points at infinity:\il{pinf}{point at infinity}\\
\il{pai}{$(y),\; (\infty)$ points at infinity}$(y)$ with $ y \in \DD$,
corresponding to $[1:y:0]$ for $\DD\neq \OO$,\\
$(\infty)$, corresponding to $[0:1:0]$ for $\DD\neq \OO$.
\end{itemize}
\item The set \il{LnDD}{$\Ln_\DD$}$\Ln_\DD$ consists of
\begin{itemize}
\item The \emph{finite lines:}\il{fl}{finite line} \il{fls}{$[u,v], [u]$
finite lines}\begin{itemize}
\item$[u,v]$, with $u,v\in \DD$; consisting of the finite points
$ (\xi,u\xi+v)$, $\xi\in \DD$, and the point $(u)$ at infinity,
\item $[u]$, with $u\in \DD$; consisting of the finite points
$ (u,\xi)$, $\xi\in \DD$, and the point $(\infty)$,\end{itemize}
\item \il{li}{$[\infty]$ line at infinity}$[\infty]$ the \il{lai}{line
at infinity}\emph{line at infinity,} consisting of the points $(\xi)$,
$\xi\in\DD$, and the point~$(\infty)$.
\end{itemize}
\end{itemize}
\end{defn}

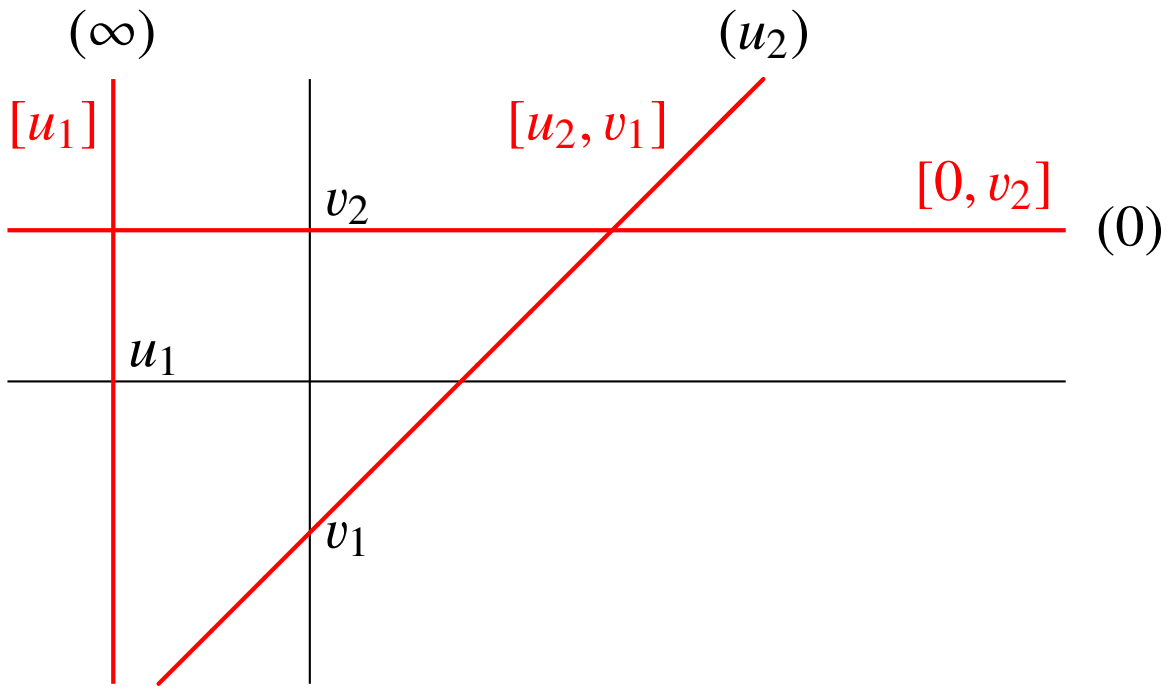
\begin{figure}[ht]\[\setlength\unitlength{1cm}
\begin{picture}(6,4.4)(-2,-2)
\put(-2,0){\line(1,0){7}}
\put(0,-2){\line(0,1){4}}
\put(.1,-1.1){$v_1$}
\put(.1,1.1){$v_2$}
\put(-1.2,.1){$u_1$}
\put(-1.6,2.2){$(\infty)$}
\put(2.7,2.2){$(u_2)$}
\put(5.2,.9){$(0)$} \red
\put(-2,1.6){$[u_1]$}
\put(1.3,1.6){$[u_2,v_1]$}
\put(4,1.2){$[0,v_2]$}
\thicklines
\put(-1.3,-2){\line(0,1){4}}
\put(-1,-2){\line(1,1){4}}
\put(-2,1){\line(1,0){7}}
\endred
\end{picture}\]
\caption{Three finite $\DD$-lines $[u_1]$, $[u_2,v_1]$ and $[0,v_2]$,
and their slopes $(\infty)$, $(u_2)$ and $(0)$ as points on the
  $\DD$-line at infinity}\label{fig-lines}
\end{figure}

The finite lines of the form $[u,v]$ may be considered as lines with
slope $u$. The slope of lines of the form $[u]$ is infinity. See
Figure~\ref{fig-lines}.

The set $\Pt_\DD$ can be identified with
$\left(\DD^3\setminus\{0\}\right)/\DD^\ast$ if $\DD\neq \OO$.

In the geometric point of view, the sets $\Pt_\DD$ and $\Ln_\DD$ play a
dual role:
\begin{itemize}
\item Two different points $p_1$ and $p_2$ in $\Pt_\DD$ determine
exactly one line $\ell \in \Ln_\DD$ such that $p_1\in \ell$ and
$p_2\in \ell$.
\item Two different lines $\ell_1$ and $\ell_2$ in $\Ln_\DD$ determine
exactly one point $p\in \Pt_\DD$ such that $p \in \ell_1$ and
$p\in \ell_2$.
\end{itemize}

A definition of the \il{prjln}{projective line}\emph{projective line}
\il{pr1D}{$\proj \DD$}$\proj\DD$ that can be used for all $\DD$ is
$\proj\DD = \DD \sqcup \{\infty\}$, considered as the
one-point-compactification of $\DD$. To give to $\proj\DD$ the
structure of an analytic manifold we glue $\DD$ and
$\proj\DD\setminus\{0\}$ along $\DD^\ast$ by the involution given by
$\xi\leftrightarrow \xi^{-1}$ for $\xi\in \DD^\ast$, and
$0\leftrightarrow\infty$.

If $\DD \neq \OO$ we can use the description
$\proj\DD = \left( \DD^2\setminus\{0\}\right)/\DD^\ast$, and write
$\xi = [\xi:1]$ for $\xi\in \DD$ and $\infty = [1:0]$.

Each line in $\Ln_\DD$ is a compact manifold of dimension $\as$, and can
be parametrized by $\proj \DD$. For instance, the line $[u]$ has
parametrization $\xi\mapsto  (u,\xi)$, $\infty \mapsto (\infty)$, and
the line $[u,v]$ has parametrization $\xi \mapsto (\xi,u\xi+v)$,
$\infty\mapsto (u)$.

If $\DD\neq \OO$ the set $\Ln_\DD$ is in one-to-one correspondence with
the set of $2$-di\-men\-sional $\DD$-linear subspaces of $\DD^3$. The
corresponding lines in $\Ln_\DD$ have $\DD$-dimension~$1$.

\subsubsection{Collineations}\label{sect-collins} We proceed with
$\DD\in \{\RR,\CC,\HH,\OO\}$. Collineations are the transformations
that take over the role of fractional linear transformations in
\S\ref{sect-bmclc}.
\begin{defn}A \il{coll}{collineation}\emph{collineation} is a pair
$(\cop,\col)$ of bijections $\cop:\Pt_\DD\rightarrow \Pt_\DD$ and
$\col : \Ln_\DD \rightarrow\Ln_\DD$ such that
\be x\in \ell \Longleftrightarrow c_P x \in c_L \ell\qquad\text{for all
} x\in \Pt_\DD\,,\;\ell \in \Ln_\DD \,.\ee

By \il{colD}{$\coll_\DD$}$\coll_\DD$ we denote the group of all
collineations.
\end{defn}

For $\DD\neq \OO$, the $\DD$-linear subspaces of $\DD^3$ with
$\DD$-dimension $2$ correspond bijectively to lines in $\projj 2  \DD$,
and are parametrized by
$\DD^\ast  \backslash \bigl(\DD^3\setminus\{0\}\bigr)$. In the
quaternionic case we need to use a variant of $\projj 2\DD$ based on a
reversal of the role of left and right multiplication. Hence we divide
out $\DD^\ast$ on the left.
\[ \bigl[c_1:c_2:c_3\bigr]\mapsto \bigl\{ x\in \DD^3: c_1 x_1+c_2x_2+c_3
x_3=0 \bigr\}\,.\]
The equation $c_1 x+c_2 y+c_3=0$ can be reformulated in the equations in
Definition~\ref{def-prpl}, depending on which coordinates $c_j$ are
zero. The left action of $A\in G_2(\DD)$ on $\DD^3$ corresponds to the
action by fractional linear transformations in $\projj 2\DD$. It also
gives an action on
$\DD^\ast \backslash \bigl(\DD^3\setminus\{0\}\bigr)$:
\[ \begin{pmatrix}x_1\\x_2\\x_3\end{pmatrix}\mapsto A
\begin{pmatrix}x_1\\x_2\\x_3\end{pmatrix}\,,\qquad (c_1,c_2,c_3)
\mapsto (c_1,c_2,c_3) A^{-1} \,.\]
This gives, for $\DD\neq \OO$, a group homomorphism
$ G_2(\DD) \rightarrow \coll_\DD$.

Some collineations have a uniform description for all normed division
algebras $\DD$. We give three examples.
\begin{enumerate}
\item[a)] Translations over $(a,b) \in \DD^2$:
\bad c_P:(x,y) &\mapsto (x+a,y+b)\,,& \qquad c_L:[u,v]&\mapsto
[u,-ua+v+b]\,,\\
(x) &\mapsto (x)\,,& [u]&\mapsto [u+a]\,,\\
(\infty) &\mapsto (\infty)\,,& [\infty]&\mapsto[\infty]\,.
\ead
Let us consider a finite point $(x,y)$ on the line $y=u x+v$. It goes to
the finite point $(x',y')$ satisfying
$y'=y+b = u x+v+ b= u(x'-a)+b+v = u x' - ua +b+v$ on the line
$[u,-ua+v+b]$. The point $(u)$ at infinity on $[u,v]$ goes to itself,
and is also the point at infinity of the line $[u,-ua+b+v]$.
\item[b)] More complicated is the involution in \cite[(4.2.1)]{Tits53},
which is determined by
\be c_P:(x,y)\leftrightarrow (x^{-1},yx^{-1})\ee on the open set
$\bigl\{(x,y)\in \DD^2\;:\; x\neq 0\bigr\}$. It extends to all points
of $\projj2\DD$ by
\badl{i} (0,y) &\leftrightarrow (y)&\qquad \text{for }&y\neq 0\,,\\
(0,0) &\leftrightarrow (0)\,,& (\infty)&\leftrightarrow (\infty)\,.
\eadl
For $\DD \neq \OO$ an easier description uses fractional linear
transformation by the matrix \be
\begin{pmatrix}0&0&1\\0&1&0\\1&0&0\end{pmatrix}\,.\ee
The corresponding involution $c_L$ in $\Ln_\DD$ satisfies
\bad \relax [u,v]&\leftrightarrow [v,u]\,,\qquad [0]\leftrightarrow
\relax[\infty]\,,\\
\relax [u]&\leftrightarrow [u^{-1}]\quad\text{ if }u\neq 0\,.
\ead
Case distinctions are needed in the check that the points on the lines
are mapped to points on the image lines.
\item[c)] The collineation depending on $t\in \RR_{>0}^\ast$
\badl{a2t} &c_P && c_L \\
(x,y)&\mapsto (t^2 x,ty)\,,&\qquad [u,v]&\mapsto[t^{-1}u,tv]\,,\\
(y)&\mapsto (t^{-1}y) \,,& [u]&\mapsto[t^2 u]\,,\\
(\infty)&\mapsto (\infty)\,,& [\infty]&\mapsto [\infty]\,,
\eadl
To see this one may use for $[u,v]$ that $y'=ty= tux+tv=t^{-1}u x'+tv$.
The point at infinity $(u)$ of the line $[u,v]$ goes to $(t^{-1} u)$.
For the line $[u]$, given by $x=u$, we use that $x' = t^2 u$.

For $\DD\neq \OO$ this collineation is given by the matrix
$\diag(t,1,t^{-1})$.
\end{enumerate}

For $\DD\neq \RR$ the map $(x,y) \mapsto (\bar x,y)$ is not a
collineation. It sends the line $[u,v]$ to the set with equation
$y=u \bar x+v$, which is not a line in the sense that we use here.

\subsubsection{Conformal structure on the projective line} Let
$\ell_1,\ell_2\in \Ln_\DD$ with $c_L\ell_1=\ell_2$ for a collineation
$(c_P,c_L)$. Then $c_P$ restricted to $\ell_1$ gives a bijection
$\ell_1\rightarrow\ell_2$. With the parametrizations of lines in
Definition~\ref{def-prpl} we get a bijection of $\proj\DD$ with itself:
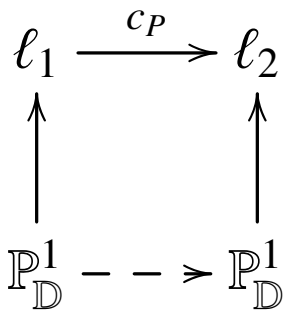
\[\xymatrix{ \ell_1 \ar[r]^{c_P} & \ell_2\\
\proj\DD\ar[u] \ar@{-->}[r]
& \proj\DD \ar[u] }\]
Tits states in \cite[\S2.5]{Tits53} that the group of transformations
obtained in this way from collineations is equal to the group of
orientation preserving conformal transformations in $\proj\DD$.

All tangent spaces at points of $\proj\DD$ are naturally isomorphic to
$\DD$, which has the orthogonal structure given by the absolute value
on $\DD$. \il{conf}{conformal transformation}Conformal transformations
preserve this absolute value up to a positive real factor.

\subsection{Hyperbolic plane}As a set, the hyperbolic plane $\hyp_\DD$
is equal to $\B_2(\DD)$.
\begin{defn}
The \il{hpl}{hyperbolic plane}hyperbolic plane \il{hypD}{$
hyp_\DD$}$\hyp_\DD$ consists of the set of points
\il{hypDP}{$\hypL_\DD, \hypP_\DD$}
\be\hypP_\DD= \bigl\{(x,y)\in \Pt_\DD: |x|^2+|y|^2<1\bigr\}\ee and the
set of lines
\be\hypL_\DD = \bigl \{ \ell \cap \hypP_\DD\;;\; \ell \in \Ln_\DD\,,
\ell \cap \hypP_\DD\neq \emptyset\}\,.\ee
\end{defn}

Two different lines in $ \hypL_\DD$ can have an empty intersection,
although the corresponding lines in $\Ln_\DD$ intersect each other. Two
different points in $\hypP_\DD$ still determine a unique line in
$\hypL_\DD$.

\begin{defn}\label{def-tG2D}By \il{tG2D}{$\cll G_2(\DD)$}$\cll G_2(\DD)$
we denote the connected component of the unit element in the subgroup
of collineations in $\coll _\DD$ that preserve the set $\hyp_\DD$.
\end{defn}

Th\'eor\`eme 6.8 in \cite{Tits53} identifies the group $\cll G_2(\OO)$
as a realization of the group $F_{4(-20)}$. We will not go through all
steps in the proof given by Tits, but will consider subgroups of
$\cll G_2(\DD)$ that generate it.

\subsubsection{The group \intitle{\cll A_2(\DD)}} The matrix $\am_r(y)$
in \eqref{amdef} occurs in all classical groups $G_r(\DD)$ and the
different occurrences are related by the inclusions that we have
chosen.

\begin{prop} {\rm The group \intitle{\cll A_2(\DD)}.}
\begin{enumerate} \item[i)] For each $t>0$ the transformation
\il{tam}{$\cll\am(y)$}
\be\label{fA} \cll\am_2(t):(x,y)\mapsto \Bigl(
\tfrac{t+t^{-1}}2x+\tfrac{t-t^{-1}}2, y\Bigr)
\Bigl(\tfrac{t-t^{-1}}2x+\tfrac{t+t^{-1}}2\Bigr)^{-1}
\qquad (x,y)\in \DD^2\,,\ee
determines a collineation in $\cll G_2(\DD)$.
\item[ii)] For $\DD=\RR, \, \CC, \, \HH$ the transformation
$\cll \am_2(t)$ describes the action, by fractional linear
transformation, of $\am_2(t) \in G_2(\DD)$ on $\B_2(\DD)$.
\item[iii)] For all normed division algebras $\DD$, the transformations
$\cll \am_2(t)$ form a group
\il{tA2}{$\cll A_2(\DD)$}$\cll A_2(\DD)\subset \cll G_2(\DD)$
isomorphic to $\RR_{>0}^\ast$.
\item[iv)] The orbit of $(0,0)$ under $\cll A_2(\DD)$ contains all
$(\xi,0)\in \B_2(\DD)$ with $\xi \in \RR\, e(0)$.
\end{enumerate}
\end{prop}

\begin{proof} Valette \cite[Theorem 4.1
(1)]{Val23} quotes from Takahashi \cite{Taka76} that this formula (with
$\log t$ as variable) describes transformations preserving $\hyp_\OO$.
(This can also be derived from
\[ 1 - |x'|^2-|y'|^2= \frac{4\bigl(1-|x|^2-|y|^2\bigr)}{\bigl| (t-t^{-1}
)x+ t+t^{-1} \bigr|^2}\]
for $t>0$ and $(x',y')  = \cll \am_2(t)\,(x,y)$.)

To see that $\cll \am_2(t)$ is a collineation we can use that all
fractional linear transformations define a collineation in the cases
$\DD=\RR, \CC,\HH$. For $\DD=\OO$ we can check that the transformation
$\cll \am_2(t)$ is conjugate in $\coll_\OO$ to the collineation
in~\eqref{a2t}, which we now denote by $\cll \am_0(t)$. Indeed, we take
the product $w= \al\dt\gm\bt\al$, where $\al(x,y)=(x-1,y)$, $\bt$ as in
example b) in \S\ref{sect-collins}, $\gm(x,y)=(-x,y)$, and
$\dt(x,y)=(2x ,y)$. Then $\cll \am_2(t) = w^{-1} \cll \am_0(t) w$.
(The check takes some work. Since we know that the factors of $w$ are
collineations, it suffices to work with $(x,y)$ in a suitable dense
set. Since only $x$ and $y$ occur as non-real quantities, we can use
associativity.) This gives part~i).

It is easy to check that $t\mapsto \cll\am_0(t)$ in~\eqref{a2t} is a
group homomorphism. This implies iii). Part ii) can be checked
directly. Part iv) follows from \eqref{fA}.\end{proof}

\subsubsection{A group of rotations} The groups $G_2(\DD)$ with
$\DD\neq\OO$ contain the subgroup \il{R2DD}{$R_2(\DD)$}$R_2(\DD)$ of
matrices \il{km}{$\km(\th),\; \cll\km(\th)$}
\be\label{km} \km(\th) = \begin{pmatrix}\cos\th& \sin \th&0\\
-\sin\th&\cos\th&0\\0&0&1\end{pmatrix}\qquad \th\in \RR/2\pi \ZZ\ee
isomorphic to $\SO(2)$. It acts on $\B_2(\DD)$ as
\be\label{tkm}\cll\km_2(\th) \,(x,y) = \bigl(
x\cos\th+y\sin\th,-x\sin\th+y\cos\th\bigr)\,.\ee
This formula makes also sense for $\OO$.
\begin{prop}For all division algebras $\DD$ the group $\cll G_2(\DD)$
contains the rotation subgroup
\il{tR2D}{$\cll R_2(\DD)$}$\cll R_2(\DD) \cong\SO(2)$ with the elements
$\cll\km_2(\th)$ as in~\eqref{tkm}.

This group fixes $(0,0)$ and preserves all sets
$\bigl\{(x,y)\in \DD^2\;:\;|x|^2+|y|^2 = k\bigr\}$ with $k\geq 0$.
\end{prop}\begin{proof}Only in the octonion case there is work to be
done.

In the cases $\th\in \pi\ZZ$ the transformations
$(x,y) \mapsto \pm (x,y)$ are collineations.

To determine the image of the line $[u,v]$ under
$\cll\km_2(\th): (x,y) \mapsto (x',y')$ with $x'=c x+s y$,
$y'=-s x+cy$, $c=\cos\th\neq0$ and $s=\sin\th\neq0$, we also use the
inverse relations $x=cx'-s y'$, $y=sx'+cy'$, to transform the equation
$y=u x+v$ into
\[ (s u+c) y' = (c u-s) x'+ v\,.\]
If $su+c\neq 0$, then we left multiply by the inverse of $su+c$ and
obtain
\[ y'= (su+c)^{-1} \bigl( (uc-s) x'\bigr)+
(su+c)^{-1} v \,.\]
Hence $v'= (su+c)^{-1} v$. In the first term on the right only two
possibly non-real octonions occur, namely $u$ and $x'$. Then
associativity holds, and we get $u'= (su+c)^{-1}(cu-s)$. We use the
fact that two octonions always generate an associative subalgebra of
$\OO$.

Checking the remaining special cases, we arrive for $\th\not\in \pi \ZZ$
at the following transformation of lines.
\bad \relax [u,v] &\mapsto \begin{cases}\bigl[ (su+c)^{-1}(cu-s),
(su+c)^{-1} v \bigr]& \text{ if } u \neq -(c/s)\,e(0)\,,\\
\bigl[ s v\bigr]&\text{ if } u= -(c/s)\,e(0)\,;
\end{cases}\\
\relax [u]&\mapsto \bigl[ (c/s)e(0),-(1/s) u \bigr]\,;\qquad \relax
[\infty]\mapsto [\infty]\,.
\ead

The check that $\cll \km_2$ is a group homomorphism does not involve
products of two non-real octonions, and causes no problems.
\end{proof}

\subsubsection{The group \intitle{\cll K_2(\DD)} and its subgroup
\intitle{\cll C_2(\DD)}}The group $\cll R_2(\DD)$ is a subgroup
of\il{tK2D}{$\cll K_2(\DD)$}
\be \cll K_2(\DD) = \bigl\{ k\in \cll G_2(\DD)\;:\; k \, (0,0) =
(0,0) \bigr\}\,.\ee

In the realization of $F_{4(-20)}$, Tits uses $\cll K_2(\OO)$ as the
maximal compact subgroup.
\begin{prop}\label{prop-K2O}The group $\cll K_2(\OO )$ is isomorphic to
the double cover \il{Spin}{$\Spin(n)$}$\Spin(9)$ of $\SO(9)$. It
preserves all sets $\bigl\{(x,y) \in \OO^2\;:\; |x|^2+|y|^2=c\bigr\}$
with $c\geq 0$, and acts transitively on each of them.\end{prop}

Proof in \cite[{\S6.3--5}]{Tits53}, where $\cll K_2(\OO)$ is
called~$\Gm_3$. We do not go through all of the approach of Tits, but
consider some subgroups of $\cll K_2(\DD)$.\smallskip

For general normed division algebras $\DD$ we
put:\il{tC2DD}{$\cll C_2(\DD)$}
\be \cll C_2(\DD)= \bigl\{ g\in \cll G_2(\DD)\;:\; g \text{ fixes
$(0,0)$, $(0)$ and $(\infty)$}\bigr\}\,.\ee
We have defined $\cll G_2(\DD)$ as a subgroup of $\coll_\DD$. For
$\DD\neq \OO$, the group $\cll G_2(\DD)$ is the quotient of $G_2(\DD)$,
defined in \eqref{GKd}, by its center. So $\cll G_2(\DD)$ acts on the
line at infinity in $\projj2 \DD$, although that line does not meet
$\hyp_\DD$ nor its boundary.

Elements of $\cll C_2(\DD)$ fix the lines $[0,0]$, $[0]$ and $[\infty]$.
So the action of an element $g\in \cll C_2(\DD)$ induces a bijection
$\ell \rightarrow g \,\ell$ for each $\ell\in \Ln_\DD$.
Parametrizations of $\ell$ and $g\,\ell$ result in a conformal
transformation in $\proj \DD$ that fixes $(0,0)$, $(0)$ and $(\infty)$.
Such transformations have the form $\xi \mapsto p \Th(\xi)$ with $p\in \RR^\ast$
and $\Th\in \SO(\as)$, with $a=\dim_\RR\DD$. So elements
$g\in \cll C_2(\DD)$ have the form
\be (x,y) \mapsto \bigl( p \Th(x), q \Ph(y) \bigr)\,,\ee
with $\Th,\Ph\in \SO(\as)$,   $p,q\in \RR^\ast$,  and $x,y\in \DD$. See
\cite[\S4.6]{Tits53}. Since $g$ has to preserve the boundary
$|x|^2+|y|^2=1$ of $\hyp_\DD$, we need  $p, q \in \{\pm1\} $.  
If $\DD=\RR$, then
$\as=1$ and $\Th$ and $\Ph$ are trivial. 
In the other cases we can adapt the sign of $\Th$ and $\Ph$, and use $p,q>0$. 

\begin{lem}\label{lem-diag}If $\DD=\RR$, $\CC$, or $\HH$, then the
elements of $G_2(\DD)$ that define transformations in $\cll C_2(\DD)$
are the diagonal matrices in $G_2(\DD)$.
\begin{enumerate}
\item[a)] $\cll C_2(\RR)$ is  contained in   $\cll R_2(\RR)$,
 and  consists of the two transformations
$(x,y) \mapsto \pm(x,y)$;
\item[b)] $\cll C_2(\CC)$ consists of the transformations
$(x,y) \mapsto (a x,b y)$, with $a,b\in \CC^\ast_1$;
\item[c)] $\cll  C_2(\HH)$ consists of the transformations
$(x,y) \mapsto (\al x \gm^{-1}, \bt  y   \gm^{-1})$,
$\al,\bt,\gm\in \HH^\ast_1 $ .
\end{enumerate}
\end{lem}
\begin{proof}The matrices in $G_2(\DD)$ that determine a transformation
$(x,y)\mapsto (x',y')$ where $x'$ depends only on $x$ and $y'$ depends
only on $y$ are the diagonal matrices. All transformations by elements
of $G_2(\DD)$ determine collineations that preserve $\B_2(\DD)$. For
$\DD=\RR$ these matrices have the form $\diag(\e,\e,1)$ with
$\e=\pm 1$, and for $\DD=\CC$ and $\DD=\HH$, the form
$\diag(\al,\bt,\gm)$ with elements in $\DD^\ast_1$. That gives the
  statements in a) and c). For b) there is the additional condition
$\al\bt\gm=1$. Taking $a=\al\gm^{-1}$ and $b=\bt\gm^{-1}$, we get
$\al\bt\gm= a\gm b \gm \gm = a b \gm^3  $, and we have to solve the
equation $\gm^3 =a^{-1}b^{-1}$, which has three solutions in the
complex numbers with absolute value $1$. The freedom in $\gm$ is given
by an element in the center of $G_2(\CC)$, and the choice of $\gm$ does
not have effect on the transformation.
\end{proof}

We now have groups $\cll G_2(\DD)$, $\adj \bigl(G_2(\DD)\bigr)$, and if
$\DD \neq \OO$ also the matrix group $G_2(\DD)$. The center of
$\cll G_2(\DD)$ is trivial, and hence it is isomorphic to
$\adj \bigl(G_2(\DD)\bigr)$. For ease of formulation we put
\il{G2O}{$G_2(\OO)$}$G_2(\OO) = \cll G_2(\OO)$.

\begin{lem}Let $\Th,\Ph\in \SO(\as)$. The transformation
$(x,y) \mapsto \bigl(\Th(x),\Ph(y)\bigr)$ in $\DD^2$ determines a
collineation, if and only if there exists $\Ps\in \SO(\as)$ such that
\be \label{tri0}\Ph(ab) = \Ps(a)\Th(b)\qquad\text{for all }a,b\in
\DD\,.\ee
\end{lem}
\begin{proof}
For $(x,y)$ on the line $[u,v]$ we have
\[ \Ph(y) = \Ph(u x) + \Ph(v)\,.\]
Since the image of this line should be a line, we need to write
$\Ph(ux) = u' \Th(x)$. With $x=e(0)$ we get
$u' = \Ph(u) \Th\bigl( e(0)\bigr)^{-1}$. Hence $u'$ depends
$\RR$-linearly on $u$, and, by the orthogonality of $\Ph$ and $\Th$,
$|u'|=\bigl|\Ph(u)\bigr)| \,\bigl|\Th\bigl( e(0) \bigr)\bigr|^{-1} 
= |u|\,|e(0)|^{-1} = |u|$. So there is $\Ps\in \O(\as)$ such that
$\Ph(ux)=\Ps(u)\Th(x)$. Taking $ x  =e(0)$ in this relation, we see that
$\Ps\in \SO(a)$.

We see that $[u,v]$ is sent to the line $\bigl[ \Ps(u), \Ph(v)\bigr]$.
For the line $[u]$ we get $(u,y) \mapsto \bigl( \Th(u), \Ph(y) \bigr)$,
and hence $[u]\mapsto \bigl[\Th(u)]$, and $[\infty] $ (being the line
through $(0)$ and $(\infty)$) goes to $[\infty]$. So the existence of
$\Ps$ suffices to conclude that the transformation determines a
collineation in $\hyp_\DD$.
\end{proof}

Relation \eqref{tri0} is a \il{trirel}{triality relation}\emph{triality
relation}. It is a very nice relation in the octonionic context. Since
$\SO(1) =\{1\}$ it is irrelevant if $\DD=\RR$.

If we apply it in cases b) and c) in Lemma~\ref{lem-diag} we get
\badl{trex} b(ux) &= \bigl(bua^{-1}\bigr)\bigl (ax\bigr)= \bigl( ba^{-1}
u\bigr) \bigl(ax)&&\text{case b)}\,,\\
\bt(u x) \gm^{-1} &= \bigr( \bt u \al^{-1}\bigr) \bigl( \al x
\gm^{-1}\bigr)&
&\text{case c)}\,,
\eadl
using associativity in both cases and commutativity in case~b).

We change the notation to $(\Th_0,\Th_1,\Th_2) = (\Ph,\Ps,\Th)$. So the
corresponding collineation is
\be\label{Th012} (x,y) \mapsto (\Th_2 x,\Th_0 y)\,,\qquad[u,v]\mapsto [
\Th_1u,\Th_0v]\,.\ee
\begin{lem}\label{lem-tri}Let $\as\in \{2,4,8\}$ and put
\il{Tas}{$\Th^\ast$}
\be\label{Tas} \Th^\ast(x) = \overline{\Th(\bar x)}\,.\ee
If the triple $(\Th_0,\Th_1,\Th_2)$ satisfies the triality relation
\be \label{tri}
\Th_0(xy) = \Th_1(x) \Th_2(y)\qquad \text{ for all }x,y\in \DD\,,\ee
then the following triples satisfy it as well:
\badl{trip6} &\bigl(\Th_1, \Th_0,\Th_2^\ast\bigr)\,,&\quad& \bigl(
\Th_2, \Th_1^\ast,\Th_0\bigr)\,,&\quad& \bigl(\Th_0^\ast,
\Th_2^\ast,\Th_1^\ast\bigr)\,,\\
&\bigl(\Th_1^\ast,\Th_2,\Th_0^\ast\bigr)\,, && \bigl( \Th_2^\ast,
\Th_0^\ast,\Th_1\bigr)\,.
\eadl
\end{lem}
\begin{proof}
We suppose that $(\Th_0,\Th_1,\Th_2)$ satisfies \eqref{tri}. In the
following computation we use that the $\Th_j$ are orthogonal and that
$\Th_j( t x) = t \Th_j(x)$ for real factors~$t$. In particular, we can
assume that $\xi\neq0$.
\begin{align}\nonumber \Th_1(\xi) \Th_2(\bar\xi\eta)& =
\Th_0\bigl(\xi(\bar\xi\eta)) = |\xi|^2 \Th_0(\eta)&&\text{(replace
$\eta$ by $\bar \xi \eta$)}\,,\\
\nonumber
\bigl|\Th_1(\xi)\bigr|^2 \Th_2(\bar \xi\eta) &= |\xi|^2
\overline{\Th_1(\xi)} \Th_0(\eta)\,&&\text{(left multiplication by
$\overline{\Th_1(\xi)}$)} ,
\displaybreak[0]\\\nonumber
|\bar\xi|^2\Th_2(\xi\eta) &= |\bar\xi|^2 \overline{\Th_1(\bar \xi)}
\Th_0(\eta)
&&\text{(replace $\xi$ by $\bar\xi$)}\,,\\
\label{tr1}
\Th_2(\xi\eta) &= \Th_1^\ast(\xi) \Th_0(\eta)&&\text{(definition of
$\Th_1^\ast$, and division by $|\bar\x|^2$)} \,.
\end{align}
So the transformation
\be p_1 : (\Th_0,\Th_1,\Th_2)\mapsto(\Th_2,\Th_1^\ast, \Th_0)\ee
preserves the set of triples satisfying relation~\eqref{tri}.

With \eqref{tr1} we obtain
\[ \Th_2^\ast(\xi \eta) = \overline{\Th_2(\bar\eta\bar\xi) } =
\overline{\Th_1^\ast(\bar \eta) \Th_0(\bar \xi) } = \Th_0^\ast(\xi)
\Th_1(\eta)
\,.\]
Hence the transformation
\be p_2 : (\Th_0,\Th_1,\Th_2) \mapsto (\Th_2^\ast, \Th_0^\ast, \Th_1)
\ee
preserves relation \eqref{tri} as well. These two transformations
generate a group isomorphic to the symmetric group on three symbols. We
have explicitly given the elements in the orbit of
$(\Th_0,\Th_1,\Th_2)$.

We followed \cite[Proposition 3.6.4]{SV00} (with a different numbering).
\end{proof}
We call triples $(\Th_0,\Th_1,\Th_2)$ that satisfy \eqref{tri}
\il{trtr}{triality triple}\emph{triality triples}. The operation
$(\Th_0,\Th_1,\Th_2) (\Ph_0,\Ph_1,\Ph_2) = (\Th_0\Ph_0,\Th_1\Ph_1,\Th_2\Ph_2)$
gives the collection of triality triples in $\SO(\as)^3$ a group
structure.\smallskip

In the case $\DD=\CC$ the group $\SO(2)$ is isomorphic to the group of
complex numbers with absolute value $1$, and acts on $\CC$ by
$z\mapsto \z z$. So \eqref{tri} takes the form
$ \z_0(xy) = (\z_1 x)(\z_2y)$, and amounts to the relation
$\z_0=\z_1\z_2$.\smallskip

The triality relation is less trivial in the cases $\DD=\HH$ and
$\DD=\OO$. We first consider it for the orthogonal transformations by
left and right multiplication \il{L}{$L_a$}$L_a:x\mapsto ax$ and
\il{R}{$R_a$}$R_a : x \mapsto xa$, with $a\in \DD^\ast_1$.

We have the triality triple $(L_aR_a, L_a,R_a)$, for $a\in \DD^\ast_1$.
It can be checked with~\eqref{altaxya}. See \cite[p~26]{Freu85}.

In the associative case $\DD=\HH$ there are also the triality triples
$(L_aR_b,L_a,R_b)$ for all $a,b\in \HH^\ast_1$ .

This is in contrast with the situation for the octonions, where we have
the following result.
\begin{thm}{\rm Triality relation for octonions. }\label{thm-tri}For
each $\Th_0\in \SO(8)$ there are $\Th_1$ and $\Th_2$ in $\SO(8)$ such
that for all $x,y\in \OO$
\be \Th_1(x) \, \Th_2(y) = \Th_0(xy)\,.\ee
The elements $\Th_1$ and $\Th_2$ are unique for a given $\Th_0$ except
for the sign change $(\Th_1,\Th_2)\mapsto (-\Th_1,-\Th_2)$.
\end{thm}\il{tri}{triality}

For a proof of the triality relation for $\OO$ see, for instance,
\cite[\S2.4]{Freu85}.\smallskip

With the list \eqref{trip6} in Lemma~\ref{lem-tri} we can also prescribe
$\Th_1$ or $\Th_2$, and then have for the other components the freedom
of a coupled sign choice.

\begin{prop}\label{prop-g} Let $\DD=\CC$, $\HH$, or $\OO$.

The connected component of the unit element in $\cll C_2(\DD)$ is
isomorphic to\il{C2DD}{$X_2(\DD)$}
\bad C_2(\DD) &= \bigl\{ (\Th_0,\Th_1,\Th_2) \in \SO(\as)^3\;:\; \\
&\qquad\qquad \Th_1(x)\Th_2(y)
= \Th_0(xy) \text{ for all }x,y\in \DD\bigr\}\,.\ead
\begin{enumerate}
\item[i)] For $j=0,1,2$ the homomorphism\il{pr}{$\ps_j$}
$\pr_j:C_2(\DD)\rightarrow\SO(\as):
(g_0,g_1,g_2) \mapsto  g_j$ is surjective.
\item[ii)] The kernel of each of the maps $\pr_j$ is
\begin{enumerate}
\item[a)] isomorphic to $\SO(2) \cong \U(1)$ if $\DD=\CC$;
\item[b)] isomorphic to $\Sp(1)$ if $\DD=\HH$;
\item[c)] isomorphic to the group with two elements if $\DD=\OO$\,.
\end{enumerate}
\end{enumerate}
\end{prop}
In the case $\DD=\RR$ we have only $C_2(\RR) = \{1\}$.
\begin{proof}If $\DD=\OO$ the statements follow from Lemma~\ref{lem-tri}
and Theorem~\ref{thm-tri}, which show that for all
$\e_0,\e_1,\e_2\in \{1,-1\}$ with $\e_0\e_1\e_2=1$ the element
$\bigl( \e_0I_8,\e_1 I_8,\e_2I_8\bigr)$ is in $C_2(\OO)$.

In the cases $\DD=\CC$ and $\DD=\HH$ we use Lemma~\ref{lem-diag} for the
surjectivity. Noting \eqref{trex} as well, we get for $\DD=\CC$
triality triples of the form $(L_{b}, L_{b/a}, L_a)$ with $a$ and $ b$
as in the lemma. If $a=1$, then we still can choose $b$ arbitrarily in
$\U(1)$.

For $\DD=\HH$ we obtain triples
$(g_0,g_1,g_2) = \bigl( L_\bt R_{\gm^{-1}}, L_\bt R_{\al^{-1}},L_\al R_{\gm^{-1}}\bigr)$.
Suppose that $\pr_2 (g_0,g_1,g_2)=I_4$, then $L_\al R_{\gm^{-1}}x=x$
for all $x\in \HH$. So $\al x = x \gm$ for all $x\in \HH$. Taking
$x=e(0)$ we get $\al=\gm$. Then $\al x = x \al$ for all $x$. Hence
$\al= \gm$ is real, and hence $\al,\gm= \pm I_4$. So
$(g_0,g_1,g_2)=(\pm L_\bt,\pm  L_\bt, I_4\bigr)$. The element $\pm \bt$
runs over $\Sp(1)$. For the kernels of $\pr_0$ and $\pr_1$ we argue
analogously.
\end{proof}

The group $\cll K_2(\DD)$ contains the connected subgroup
$\cll R_2(\DD)$ and the subgroup $\cll C_2(\DD)$, with intersection
equal to $\bigl\{\cll \km_2(0),\cll \km_2(\pi)\bigr\}$.
\begin{prop}\label{prop-K2}{\rm Maximal compact subgroup}
\begin{enumerate}
\item[i)]If $\DD=\RR$, $\CC$, or $\HH$, then $\cll K_2(\DD)$ is equal to
the quotient of $K_2(\DD)$ by the center of $G_2(\DD)$, and it is
generated by $\cll R_2(\DD)$ and $\cll C_2(\DD)$.
\item[ii)] If $\DD=  \OO$, then $\cll K_2(\OO)$ is isomorphic to
$\Spin(9)$.
\end{enumerate}
\end{prop}
\begin{proof}The case $\DD=\OO$ is covered by the results of Tits quoted
in Proposition~\ref{prop-K2O}. He uses various geometrical arguments,
involving polarities, and knowledge of the group of conformal
transformations of $\proj \OO$.\smallskip

For $\DD=\RR$ the maximal compact subgroup of $\SO_o(2,1)$ is isomorphic
to $\SO(2)$. Its image in $\cll G_2(\RR)$ is equal to the group
$\cll K_2(\RR)$.

For $\DD=\CC$ and $\HH$ we have seen in Lemma~\ref{lem-diag} that
$\cll C_2(\DD)$ is the image of the group of diagonal matrices in
$G_2(\DD)$. This group is contained in $K_2(\DD)$. The group $K_2(\DD)$
also contains the rotation group $R_2(\DD)$ of matrices $\km(\th)$ in
\eqref{km}. It suffices to show that the groups $R_2(\DD)$ and
$C_2(\DD)$ generate $K_2(\DD)$.

The Lie algebra \il{Lie}{$\Lie(\cdot)$}$\Lie\bigl(K_2(\DD)\bigr)$
consists of the matrices
\be \begin{pmatrix} a & d & 0\\ -\bar d &b & 0\\0&0& c
\end{pmatrix}\qquad a,b,c\in \DD_i, \; d\in \DD\,, \ee
with the additional condition $a+b+c=0$ if $\DD=\CC$. The Lie algebra
$\Lie\bigl(C_2(\DD)\bigr)$ is determined by $d=0$, and
$\Lie\bigl(R_2(\DD)\bigr)$ is spanned by
\[\rr=\begin{pmatrix}0&1&0\\-1&0&0\\0&0&0\end{pmatrix}\,.\]

We take the Lie bracket
\[ \bigl[ \diag(a,0, -a ), \rr \bigr] =
\begin{pmatrix}0&a&0\\a&0&0\\0&0&0\end{pmatrix}\,,\]
for $a\in \DD_i$. Since $\DD=  \RR \oplus \DD_i$, the Lie algebra
$\Lie\bigl(K_2(\DD)\bigr)$ is generated by the Lie algebras of
$C_2(\DD)$ and $R_2(\DD)$. So $C_2(\DD)$ and $R_2(\DD)$ generate an
  open subgroup of $K_2(\DD)$, which is equal to $K_2(\DD)$ since
$K_2(\DD)$ is connected.
\end{proof}

\subsection{Ball model}\label{sect-bmO}The results of Tits show that
$\cll G_2(\OO)$ is a realization of $F_{4(-20)}$ that acts on
$\B_2(\OO)$ and on its closure $\B_2(\OO)\cup \partial \B_2(\OO)$
by analytic transformations. The group $\cll K_2(\OO) \cong \Spin(9)$ is
the subgroup fixing $(0,0)$. This shows that $B_2(\OO)$ is the ball
model of $\sy 2(\OO)$.

This section gives more than just a proof. Although not completely
discussing the proof of Tits, we have given information on several
subgroups of $\cll G_2(\OO)$. This approach, applied with
$\DD\neq \OO$, shows that the spaces $\sy 2(\DD)$ in the lowest row in
Figure~\ref{fig-symsp} have an additional geometric structure with
$\DD$-lines that are submanifolds of real dimension
$\as = \dim_\RR \DD$.

In the case $\DD=\RR$ these lines have real dimension one. The space
$\B_2(\RR)$ is the Beltrami-Klein model of the real hyperbolic plane,
with geodesics that are the intersections of Euclidean straight lines
with the unit disk in $\RR^2$.

\section{Groups associated to the inclusion relation \intitle{\sy
2(\HH)\subset \sy 2
(\OO)}} \label{sect-inj}
The case $\sy 2(\HH) \rightarrow \sy 2(\OO)$ in Theorem~\ref{thm-scheme}
has still to be considered. We have to show that there are groups
$G' \subset G$ such that $\sy 2 (\HH) = G'/L'$ and $\sy 2 (\OO) = G/L$
such that the injection $j:\sy 2 (\HH) \rightarrow \sy 2 (\OO)$ is
equivariant for the action of $G'$.

We follow the approach in \S\ref{sect-injmh} with $G=\cll G_2(\OO)$,
$L = \cll K_2(\OO)$, and $G'=  \res_j \bigl(\cll G_2(\OO)\bigr)$. Then
$G'$ acts on $\sy 2(\HH)$. Our task is to show that $\cll G_2(\HH)$ is
contained in the image of $G'$. Then we will take $L'$ as the inverse
image of $\cll K_2(\HH)$.

In view of the Cartan decomposition of $\cll G_2(\HH)$ it suffices to
show that the subgroups $\cll A_2(\HH)$, $\cll R_2(\HH)$, and
$\cll C_2(\HH)$ are contained in the image of the group $\res _j
\bigl( \cll G_2(\OO) \bigr)$. Here we use Proposition~\ref{prop-K2}~i),
which implies that $\cll K_2(\HH)$ is generated by $\cll R_2(\HH)$ and
$\cll C_2(\HH)$.

\begin{lem}\label{lem-A2R2}
The groups $\cll A_2(\OO)$ and $\cll R_2(\OO)$ are contained in
$\res_j\bigl(\cll G_2(\OO)\bigr)$, and have $\cll A_2(\HH)$ and
$\cll R_2(\HH)$ as their image in $\cll G_2(\HH)$.
\end{lem}
\begin{proof}
The formulas in \eqref{fA} and \eqref{tkm} describe injective
homomorphisms $\cll \am_2:\RR_{>0}^\ast \rightarrow \cll G_2(\DD)$ and
$\cll \km_2:\RR/2\pi \ZZ\rightarrow \cll G_2(\DD)$ for each normed
division algebra $\DD$ compatible with the inclusions in~\eqref{dai}.
In particular, the collineations $\cll \am_2(t)$ and $\cll \km_2(\th )$
are in $\res _j \bigl( \cll G_2(\OO)\bigr)$. These formulas show that
$\cll  A_2(\HH) \subset \cll A_2(\OO)^{\cj_\OO}$ and
$\cll R_2(\HH) \subset \cll R_2(\OO)^{\cj_\OO}$, and that
$\cll A_2(\OO)$ and $\cll R_2(\OO)$ are contained in
$\res j \bigl( \cll G_2(\OO)\bigr)$.
\end{proof}

\begin{lem}\label{lem-iC2} {\rm Intersection of $\cll C_2(\OO)$ with
$\res_j\bigl( \cll G_2(\OO)\bigr)$}
\begin{enumerate}
\item[i)] Under the isomorphism $\cll C_2(\OO)\cong C_2(\OO)$ in
Proposition~\ref{prop-g} the elements $(g_0,g_1,g_2) \in \SO(8)^3$ that
correspond to elements of the intersection $\cll C_2(\OO)$ with
$\res_j\bigl( \cll G_2(\OO)\bigr)$ have the form
\be g_j = \begin{pmatrix} A_j&0\\0&B_j\end{pmatrix}\qquad(j=0,1,2)\ee
with orthogonal $\RR$-linear maps $A_j: \HH \rightarrow \HH $ and
$B_j : \HH^\perp\rightarrow \HH^\perp$, for $j=0,1,2$. (By $\HH^\perp$
we denote $\bigoplus_{l=4}^7 \RR \, e(l)$.)\il{HHP}{$\HH^\perp$}
\item[ii)] The matrices $B_j$ can be expressed in orthogonal matrices
$C_j$ in $\O(4)$ such that for $\xi,\eta,\z\in \HH$:
\bad B_1\bigl( e(4) \xi ) &= e(4) C_1 (\xi)\,,& \qquad B_2\bigr(\eta
e(4)\bigr)= C_2(\eta) e(4)\,,\\
B_0\bigl( e(4) \z \bigr)&= e(4) C_0 (\z)\,.\ead
\item[iii)] The triality relation
\be g_1(\xi) g_2(\eta) = g_0(\xi\eta)\qquad \text{ for }\xi,\eta\in
\OO\ee
is equivalent to the relations
\badl{ACrel} A_1(\xi) A_2(\eta) &= A_0(\xi\eta) &\qquad C_1(\xi)
C_2(\eta) &= A_0^\ast(\xi\eta)\,,\\
A_2(\xi) C_1(\eta)&= C_0(\xi \eta)\,,& A_1^\ast(\xi) C_2^\ast(\eta) &=
C_0( \xi\eta )\,,
\eadl
for all $\xi,\eta \in \HH$.
\end{enumerate}
\end{lem}
\begin{proof} The requirement that $g_j(\xi) \in \HH$ if $\xi\in \HH$,
implies that the $8\times 8$ matrix representing $g_j$ on the basis
$e(j)$, $0\leq j \leq 7$ is given by a matrix
$\begin{pmatrix} A_j &P_j\\0&B_j \end{pmatrix}$, in $(4,4)$ block form.
The orthogonality of $g_j$ implies that $P_j=0$, and that $A_j$ and
$B_j$ are in $\O(4)$. This gives part~i). We have
$\det A_j = \det B_j=\pm 1$, and $A_j$ and $B_j$ are not necessarily in
$\SO(4)$.

We have $\HH^\perp=e(4)\HH = \HH e(4)$. This provides us with different
ways to relate a linear map $b:\HH^\perp\rightarrow \HH^\perp$ to a
linear map $c: \HH\rightarrow\HH$ by composition:
$c  = L_{e(4)}^{-1} b L_{e(4)}$, or $c=R_{e(4)}^{-1} b R_{e(4)}$. We
use
\[ b\bigl( e(4) \xi ) = e(4) c_l(\xi) \quad \text{ and }\quad b\bigl(\xi
e(4)\bigr)
= c_r(\xi) e(4)\qquad \xi\in \HH\,,\] which results in possibly
different maps $c_l,c_r:\HH\rightarrow\HH$. In part~ii) we make a
convenient choice. Thus, we express each element $g_j$ as a pair of
real matrices describing linear maps $\HH\rightarrow\HH$.

The assumption that $(g_0,g_1,g_2)$ is a triality triple can be
expressed as
\begin{align}\label{rl1} (A_1 \xi) (A_2 \eta) &= A_0(\xi\eta)\,,\\
\label{rl2}
B_1(e(4)\xi)B_2 (\eta e(4)) &= A_0 \bigl( (e(4)\xi) (\eta e(4))
\bigr)\,,\\
\label{rl3}
B_1(e(4)\xi) A_2(\eta)& = B_0\bigl( (e(4)\xi)\eta\bigr)\,,\\
\label{rl4}
A_1(\xi)
B_2( \eta e(4)) &= B_0 \bigl(\xi(\eta e(4)) \bigr)\,,
\end{align}
for all $\xi,\eta\in \HH$. To prove the lemma we have to formulate each
of these relations in terms of the $A_j$ and $C_j$.

The relation \eqref{rl1} is just the triality relation for
$(A_0,A_1,A_2)$ over $\HH$. In the other relations the variables $\xi$
and $\eta$ stand for quaternions. As long as $e(4)$ is present, we have
to be careful with associativity.

We rewrite \eqref{rl2} using \eqref{altaxya} twice:
\begin{align*}
B_1\bigl( e(4)\xi\bigr) B_2\bigl(\eta e(4) \bigr) =
\begin{cases} \bigl( e(4)
C_1(\xi) \bigr) \bigl( C_2(\eta)e(4) \bigr) = e(4) \bigl(
C_1(\xi)C_2(\eta) \bigr) e(4)\,,\\
\\
A_0\Bigl( (e(4)\bigl( \xi \eta) \bigr) e(4) \Bigr)\,.\end{cases}
\end{align*}
We check that $e(4) x e(4) = - \bar x$ for all $x\in \HH$, and obtain
\begin{align}\nonumber
- \overline{ C_1(\xi) C_2(\eta)} &= A_0(-\overline{\xi\eta})\,,\\
\label{r2}
C_1(\xi) C_2(\eta) &= A_0^\ast(\xi\eta)\,.
\end{align}
We use that the involution $\Th\mapsto \Th^\ast$ on $\SO(\as)$
in~\eqref{Tas} extends to $\O(\as)$.

As a preparation for the last two relations we check first that for
$\xi,\eta\in \HH$
\be \label{xerels}e(4)((e(4)\xi)\eta) = - \eta\xi\,,\qquad e(4)(\xi(\eta
e(4)))=-\bar \xi\bar \eta\,.\ee

We use the first one of these two relations for~\eqref{rl3}. On the
right-hand side we get
\begin{align*}
B_0 \Bigl( \bigl( e(4)\xi\bigr)\eta \Bigr) &= B_0 \Bigl(- e(4)^2 \bigl(
\bigl( e(4)\xi\bigr)\eta \bigr)\Bigr)
= - B_0 \Bigl( e(4) \bigl( e(4)\bigl( \bigl( e(4)\xi\bigr)\eta
\bigr)\bigr)\Bigr)
\displaybreak[0]\\
&= - e(4) C_0\Bigl(e(4)\bigl( \bigl( e(4)\xi\bigr)\eta
\bigr)\bigr)\Bigr)
=- e(4) C_0 \Bigl( - \eta\xi \Bigr)
= e(4) C_0\bigl( \eta\xi\bigr)\,.
\end{align*}
On the left we use the same relation, now with $C_1(\xi)$ in the role of
$\xi$ and $A_2(\eta)$ in the role of $\eta$:
\begin{align*}B_1\bigl( e(4) \xi \bigr) A_2(\eta)&= \bigl( e(4)C_1(\xi)
\bigr)\, A_2(\eta)
= - e(4)^2 \Bigl(\bigl( e(4)C_1(\xi) \bigr)\, A_2(\eta\Bigr)
\displaybreak[0]\\
&= - e(4) \Bigl( e(4) \Bigl(\bigl( e(4)C_1(\xi) \bigr)\, A_2(\eta)\Bigr)
\Bigr)
= -e(4)\Bigl( - A_2(\eta) C_1(\xi)\Bigr)\displaybreak[0]\\
&= e(4) \Bigl( A_2(\eta)C_1(\xi)\Bigr)\,.
\end{align*}
In the resulting equality we divide out the factor $e(4) $ on the left,
and reverse the role of $\xi$ and $\eta$:
\be\label{r3} A_2(\xi) C_1(\eta) = C_0(\xi\eta)\,.\ee

We handle \eqref{rl4} in a similar way, twice using the second equality
in~\eqref{xerels}.
\begin{align}\nonumber
A_1(\xi) B_2\bigl((\eta e(4)\bigr)&=A_1(\xi) \bigl( C_2(\eta) e(4)\bigr)
= - e(4) \bigl( e(4)A_1(\xi) \bigl( C_2(\eta) e(4)\bigr)\bigr)\\
\nonumber
& =e(4) \bigl(\overline{ A_1(\xi) } \;\overline{C_2(\eta)}\bigr)
=e(4)\bigl( A_1^\ast(\bar\xi) C_2^\ast(\bar\eta)\bigr)\,,
\displaybreak[0]\\
\nonumber
B_0\bigl( \xi(\eta e(4)\bigr)&=- B_0\Bigl(e(4)^2 \bigl(\xi(\eta
e(4))\bigr) \Bigr)
= - B_0\Bigl( e(4) \bigl(-\bar\xi\bar \eta\bigr)\Bigr)
= e(4)\, C_0\bigl( \bar \xi\bar \eta\bigr)\,,\displaybreak[0]\\
\label{r4} A_1^\ast(\xi) C_2^\ast(\eta) &= C_0(\xi\eta)\,.\qedhere
\end{align}

\end{proof}

\begin{lem} {\rm Restriction of the group
$\cll G_2(\OO)$}\label{lem-imG2}
\begin{enumerate}
\item[i)] The group $\cll G_2(\HH)$ is contained in the image of
$\res_j \bigl( \cll G_2(\OO)\bigr)$.
\item[ii)] The group $\zres_j\bigl( \cll G_2(\OO)\bigr)$ is compact. In
particular, it is isomorphic to $\HH_1^\ast \cong \Sp(1)$.
\end{enumerate}
\end{lem}
\begin{proof} Lemma~\ref{lem-A2R2} shows that $\cll A_2(\HH)$ and
$\cll R_2(\HH)$ are contained in the image. Together with
$\cll C_2(\HH)$ these groups generate $\cll G_2(\HH)$.
Lemma~\ref{lem-iC2} describes elements of
$\cll C_2(\OO)\cap \res_j\bigl(\cll G_2(\OO)\bigr)$ with two triples
$(A_0,A_1,A_2)$ and $(C_0,C_1,C_2)$ of elements of $\O(4)$. The triple
$(A_0,A_1,A_2)$ determines the image in $\cll C_2(\HH)$.

Lemma~\ref{lem-diag} states that all transformations in $\cll C_2(\HH)$
are of the form
\[(x,y) \mapsto \bigl( \al x \gm^{-1},\bt y\gm^{-1}\bigr)\]
with $\al,\bt,\gm\in \HH^\ast_1$. This implies\be A_0(x)
= \bt x\bar \gm \,,\qquad A_1(x) = \bt x \bar \al\,,\qquad A_2(x) = \al
x \bar \gm\,,\ee
since $A_0(\xi) = \bt \xi\bar\gm$, and $A_2(\eta)= \al\eta\bar \gm$
according to \eqref{Th012}, and then $A_1(\xi)=\bt\xi\bar \al$
according to the triality relation.

We have to show that there is a triple $(C_j)$ as in part~iii) of
Lemma~\ref {lem-iC2}. We now work in $\HH$, and can use associativity.
We take $C_1(x)= \gm x$ and $C_2(x) = x \bar\bt$. Then, using that
conjugation changes the order, we obtain
\[ C_1(\x)C_2(\eta) = \gm\xi\eta \bar\bt = \overline{ \bt
\overline{\xi\eta} \bar \gm} = A_0^\ast(\xi\eta)\,.\]
This is the second relation in part iii) of Lemma~\ref{lem-iC2}. The
third relation gives
\[ C_0(\xi\eta) = A_2(\xi) C_1(\eta) = \al\xi\bar\gm \gm \eta = \al \xi
|\gm|^2 \eta = \al \xi\eta \,.\]
So we know $C_0$ as well:
\be C_0x= \al x\,,\qquad C_1 x = \gm x\,,\qquad C_2x =x\bar \bt\,. \ee
For part i) there remains to check the last relation:
\[ A_1^\ast(\xi) C_2^\ast(\eta) = \overline{ \bt \bar \xi \bar \al}\;
\overline{\bar \eta \bar\bt} = \al\xi \bar \bt \bt \eta = \al \xi \eta
= C_0(\xi\eta)
\,.\]

For part ii) we have to find the possibilities for the triple
$(C_0,C_1,C_2)$ in Lemma \ref{lem-iC2} if
$(A_0,A_1,A_2) = (I_4,I_4,I_4)$. The relations in \eqref{ACrel} imply
that for $\xi,\eta\in \HH$
\be \label{Crels}C_1(\xi)C_2(\eta) = \xi\eta\,,\quad \xi C_1(\eta) =
C_0(\xi\eta)\,,\quad \xi C_2^\ast(\eta)=C_0(\xi\eta)\,.\ee

The specialization $\xi=e(0)$ in the second and the third relation
implies that $C_0=C_1=C_2^\ast$. Put $\al=C_0\bigl(e(0)\bigr)$. Then
also $C_1\bigl(e(0)\bigr)=\al$, and
\[ C_2\bigl( e(0)\bigr)= \overline{C_2(\overline{e(0)} \bigr)}=
\overline{C_0(e(0))} = \bar \al \,.\]
Furthermore, $|\al|= |e(0)|=1$, since the $C_j$ are orthogonal.

Specialization $\eta=e(0)$ gives the relations
\be C_0(\xi) \bar\al = \xi\,,\quad \xi\al = C_0(\xi)\,, \quad \xi\al =
C_0(\xi)\,.\ee
This leads to $C_0(\xi)=C_1(\xi)=\xi\al$ and $C_2(\xi)=\bar \al \xi$,
which can be checked to satisfy \eqref{Crels}. So
$\zres_j\bigl( \cll G_2(\OO)\bigr)$ is isomorphic to $\HH^\ast_1$.
Hence it is compact.
\end{proof}

\subsection{Completion of the proof of
Theorem~\ref{thm-scheme}}\label{sect-cpf}
\begin{proof} Lemma~\ref{lem-imG2} shows that the image of the group
$\res_j\bigl( \cll G_2(\OO)
\bigr)$ in the transformations of $\sy 2(\HH)$ contains the group
$\cll  G_2(\HH) $.

To handle the inclusion $\sy 2(\HH) \rightarrow \sy 2(\OO)$ we take
$G=\cll G_2(\OO)$ with maximal compact subgroup $K=\cll K_2(\OO)$. We
take $G'\subset G $ equal to the connected component of the unit
element in the inverse image of $\cll G_2(\HH)$ in
$\res_j\bigl( \cll G_2(\OO)\bigr)$. By part ii) in Lemma~\ref{lem-imG2}
the inverse image of $\cll K_2(\HH)$ in
$\res_j\bigl( \cll G_2(\OO)\bigr)$ is compact. We take $K'$ equal to
the connected component of the unit element in this inverse image. Then
$\sy 2(\HH) \cong G'/K'$ is contained in $G/K\cong \sy 2( \OO)$, and
$K'$ is the maximal compact subgroup of~$G'$. See~\S\ref{sect-injmh}.
\end{proof}



\section{Extension}\label{sect-ext} For non-compact symmetric spaces
\il{S}{$S$ symm. space}\il{G}{$G$}\il{K}{$K$}$S=G/K$ of real rank one
with real dimension \il{ds}{$\ds=\dim_\RR S$}$\ds$, the Iwasawa
decomposition $G=NAK$ gives a realization of $S$ in
$\RR^{\ds-1}\times \RR_{>0}$, where we use that the group $N$ is
isomorphic to $\RR^{\ds-1}$ as an analytic manifold, and $A$ is
isomorphic to $\RR_{>0}^\ast$ as a Lie group. The action of $G$ on this
realization is given by transformations that are analytic in the
coordinates $(x,y) \in \RR^{\ds-1}\times (0,\infty)$.

In the example $S=\SL_2(\RR)/\SO(2)$, this leads to
$\RR \times (0,\infty)$ which can be identified with the complex upper
half-plane \il{uhp}{$\uhp$}$\uhp$. The group $\SL_2(\RR)$ acts by
fractional linear transformations in the complex variable $z$ on
$\uhp$. This action extends to $z\in \proj\CC$. The compact manifold
$\proj\CC$ contains $\uhp$. The lower half-plane $\uhp^-$ is another
realization of $S$, with the opposite orientation. These two
half-planes have $\proj\RR$ as their common boundary. The subsets
$\uhp$, $\uhp^-$ and $\proj\RR$ are the orbits of $\SL_2(\RR)$ in the
compact analytic manifold $\proj\CC$.

In \cite[\S7.1]{ccro2} we generalize this construction. For general
non-compact symmetric spaces $S=G/K$ of rank one, we use the
coordinates $(x,y) \in \RR^{\ds-1}\times \RR$ to define $  S  $ as the
analytic manifold $\RR^{\ds-1}\times(0,\infty)$, and put
\il{Sm}{$S^-$}$S^- = \RR^{\ds-1}\times
(-\infty,0)$. We use
\il{j}{$J:S \leftrightarrow S^-$}$j:\RR^\ds\rightarrow\RR^\ds: 
(x,y) \mapsto
(x,-y)$ to describe the action of $G$ on $S^-$ by $g\, j(x,y) = j
g\,(x,y)$. The common boundary $\partial
S$ of $S$ and of $S^-$ can be described as $\bigl\{ (x,0)\;:\; x\in
\RR^{\ds-1} \bigr\} \cup\{\inft\}$. This gives a realization of
$\partial S$ as $G/MAN\cong K/M$, where \il{M}{$M\subset K$}$M$ is the
centralizer of $A$ in $K$. The one-point compactification
\il{hS}{$\hat S$}$\hat S = \RR^\ds \cup\{\inft\}$ can be provided with
the structure of an analytic manifold with analytic action of $G$,
inducing the natural actions of $G$ on $S=G/K$ and on $\partial
S = G/NAM \cong K/M$. See \cite[Proposition 7.3]{ccro2}.

With \il{orgn}{$\orgn,\;\orgn^-$}$\orgn\in S$ given by $(x,y)=(0,1)$,
and $\orgn^- = j \orgn =
(0,-1)$, we get an isomorphism of analytic manifolds
\[ \hat S \setminus\{\orgn,\orgn^-\} \cong (K/M) \times (-1,1)\,,\]
extending the isomorphism $S\setminus \{\orgn\} \cong (K/M) \times
(0,1)$ given by $k\am(t) \leftrightarrow 
(kM,t^{-1})$, corresponding to the Cartan decomposition, and to the
coordinatization of $\RR_{>0}^\ast\ni t \rightarrow \am(t)\in A$.
\smallskip

This formulation of the extension suffices in \cite{ccro2}, which does
not use the classification of symmetric spaces with real rank one.

\section{The sphere model}\label{sect-sphm}We have given in Sections
\ref{sect-bmclc} and~\ref{sect-hyppl} the ball model of all symmetric
spaces of rank one $\sy r(\DD)$ as the set
$\B_r(\DD)=\bigl\{ \xi\in \DD^r\::\; \|\xi\|<1\bigr\}$ with a group
action by analytic transformations. In the classical cases, this action
is described by fractional linear transformations of the matrix
group~$G_r(\DD)$; see Lemma~\ref{lem-flt}. In the exceptional case
$\sy 2(\OO)$, we define, for ease of formulation, the group $G_2(\OO)$
to be equal to the group $\cll G_2(\OO)$ of collineations in
$\projj 2 \OO$ preserving $B_2(\OO) \subset \projj 2 \OO$. In all cases
the description of the group action extends analytically to the
boundary
\[\partial \B_r(\DD) = \bigl\{\xi\in \DD^r\;:\; \|\xi\|=1\bigr\}\,.\]

We put \il{smdl}{$\sphm r(\DD)$}
\be \label{smdl} \sphm r (\DD) = \bigl\{ (\xi,\tau) \in
\DD^r\times\RR\;:\; \|\xi\|^2+\tau^2=1\bigr\}\,. \ee
The coordinate $\tau$ is real by definition. The relation implies that
$\tau\in [-1,1]$ and $\|\xi\|\leq 1$.

Considering $\DD^r$ as $\RR^{\as r}$, the space $\sphm r(\DD)$ is the
unit sphere in $\RR^{\as r+1}$. It is an analytic manifold. For
$(x_0,\cdots, x_{\as r})$ in the sphere, we can use
$(x_0,\dots,x_{\as r-1})$ as coordinates on the hemispheres
$x_{\as r}>0$ and $x_{\as r}<0$.\ The role of $x_{\as r}$ can be taken
by any of the other coordinates.

There are injective maps \il{eplm}{$e_+,\;e_m$}
$e_+, e_-:\left( \B_r(\DD) \cup \partial \B_r(\DD) \right)
\rightarrow \sphm r(\DD)$
\be e_\pm \xi = \Bigl( \xi,\pm \sqrt{1-\|\xi\|^2}\Bigr)\,.\ee
These maps are continuous, and analytic on the open subset $B_r(\DD)$,
and coincide on $\partial \B_r(\DD)$.
Given the description of the extension $\hsy r (\DD)$ in
\S\ref{sect-ext}, this implies that we have a bijective continuous map
$\sphm r(\DD)\rightarrow \hsy r(\DD)$. By this bijection the action of
$G_r(\DD)$ on $\hsy r(\DD)$ induces an action of $G_r(\DD)$ on
$\sphm r(\DD)$.

Both $\sphm r(\DD)$ and $\hsy r(\DD)$ are analytic manifolds. The subset
of $\sphm r(\DD)$ determined by $\tau\neq 0$ corresponds to
$\sy r(\DD) \sqcup \sy r(\DD)^-  \subset \hsy r(\DD)$. On these subsets
the analytic structures are the same.
\begin{lem}The bijective continuous map
$\sphm r(\DD)\rightarrow \hsy r(\DD)$ is an isomorphism of analytic
manifolds.
\end{lem}
\begin{proof}The subset of $\sphm r(\DD)$ given by $\tau \neq 0 $
consists of two connected components, isomorphic as analytic varieties
to $\sy r(\DD)$ and $\sy r^-(\DD)$ in $\hsy r(\DD)$. So we need to
compare only the analytic structure of a neighborhood of
$\partial \sy r(\DD)$ in $\hsy r(\DD)$ with the analytic structure of a
neighborhood of the set given by $\tau=0$ in $\sphm r(\DD)$. By
\cite[(7.5) and Lemma 7.2]{ccro2} the analytic structure of
$\hsy r(\DD)\setminus\{\orgn,\orgn^-\}$ is given by
$\left(K_r(\DD)/M_r(\DD) \right) \times(-1,1)$, where the coordinate in
$(-1,1)$ is called $\tau$. To avoid confusion with $\tau$ in
\eqref{smdl} we write this coordinate as $\frac1t$. The Cartan
decomposition gives the description of $\sy r(\DD)$ as
$(K/M) \times(0,1)$ with
$\bigl(k M, \frac1t\bigr) \mapsto k \am_r(t) \,\orgn$, and similarly
$\sy r^-(\DD) \cong (K/M) \times(-1,0)$. The common boundary
$\partial \sy r(\DD) = \partial \sy r^-(\DD)$ has analytic structure
given by $(K/M) \times \{0\}$. The set
$\hsy r(\DD) \setminus \{\orgn,\orgn^-\}$ corresponds to
$\sphm r(\DD) \setminus \bigl\{ (0,1) , (0,-1) \}$, which has also the
product structure $\bigl( K_r(\DD) / M_r(\DD)\bigr) \times (-1,1)$. We
have to compare the analytic structures of $\hsy r(\DD)$ near
$\partial \sy r(\DD)$ with the analytic structure of $\sphm r (\DD)$
near points with $\tau=0$.

The action of $K$ on $\sphm r(\DD)$ keeps the coordinate $\tau$
unchanged, and the action of $K$ on $\hsy r (\DD)$ also preserves the
analytic structure, and involves only the factor in $K/M$ on
$\hsy r(\DD)\setminus\{\orgn,\orgn^-\}$. It remains to compare the
analytic function $\frac 1t$ on $\hsy r(\DD)$ near $\frac 1t=0$ with
the analytic function $\tau$ on $\sphm r(\DD)$ near $\tau=0$.

We write $\xi=(\xi_0,\ldots,\xi_{r-1})= (\xi_0,\th)$ with $\xi_0\neq 0 $
in a neighborhood of $1$, and $\th=(\xi_1,\ldots,\xi_{r-1})$ in a
neighborhood of $0\in \DD^{r-1}$. For $t>0$ near $\infty$
\be\label{am-a} \am_r(t) \xi = \biggl( \frac{t+t^{-1}}2 \xi_0 +
\frac{t-t^{-1}}2, \th \biggr) \,\Bigl( \frac{t-t^{-1}}2
\xi_0+\frac{t+t^{-1}}2 \Bigr)^{-1}\,. \ee
In the exceptional case this is the action of $\cll \am_2(t)$ in
\eqref{fA}. We write \il{tr}{$\tr$}$\tr x=x+\bar x$.
\begin{align*}
(\tau')^2 &=
1-\frac{\bigl|(t+t^{-1})\xi_0+t-t^{-1}\bigr|^2+4\|\th||^2}{\bigl|
(t-t^{-1})\xi_0 + t+t^{-1}\bigr|^2}
\displaybreak[0]\\
&= 1-\frac{ (t+t^{-1})^2 |\xi_0|^2 + (t-t^{-1})^2 +(t^2-t^{-2}) \tr
\xi_0 + 4\|\th\|^2} { (t-t^{-1})^2 |\xi_0|^2 + (t+t^{-1})^2 +
(t^2-t^{-2})\tr \xi_0}
\displaybreak[0]\\
&= \frac{- 4 |\xi_0|^2 + 4 -4\|\th\|^2}{(t-t^{-1})^2 |\xi_0|^2
+ (t+t^{-1})^2 + (t^2-t^{-2})\tr \xi_0}
\displaybreak[0]\\
&= \tau^2 \, \frac {4 t^2}{ (t^2-1)^2 |\xi_0|^2
+ (t^2+1)^2 + (t^4-1)\tr \xi_0}\,.
\end{align*}
This gives the action $(\xi,\tau) \mapsto (\xi',\tau')$ of $\am_r(t)$
for $t>0$. Its analytic extension to $\frac 1t \in (-1,1)$ describes
this action by
\be\label{tau-a} (\xi,\tau) \mapsto \left( \xi', \frac{2\tau}{ t
\sqrt{(1-t^{-2})^2 |\xi_0|^2 + (1+t^{-2})^2
+ (1-t^{-4})\tr \xi_0 }}\right)\,.\ee
The transformation of $\tau$ is a function of $t^{-1}$ that is analytic
in a neighborhood of~$0$, with a non-zero derivative. By the analytic
implicit function theorem we can mutually express $\frac 1t$ and
$\tau $ in an analytic way on some neighborhood of $0$ in~$\RR$. Taking
locally analytic coordinates $c_1,\ldots, c_{\ds-1}$ on $K/M$, we get
coordinate systems $c_1,\ldots, c_{\ds -1}, \frac 1t$ and
$c_1,\ldots,c_{\ds-1},\tau$ that we can express in terms of each other
by inverse analytic transformations.
\end{proof}

\begin{lem}\label{lem-actsphm}If $\DD\neq \OO$ we can describe the
action of $g=\begin{pmatrix}A&b\\c&d\end{pmatrix} \in G_r(\DD) $, in
$(r,1)$ block form, by
\be \label{actsphprj}g \, (\xi,\tau) = \Bigl( (A\xi+b)(c\xi+d)^{-1}
,\frac{\tau}{|c\xi+d|}\Bigr)\,.\ee
\end{lem}
\begin{proof}We consider
$\left( \DD^r\times\RR\times \DD\setminus\{(0,0,0)\}\right)\bigr/ \DD^\ast$
with the right action of $\al\in \DD^\ast$ given by
$(\xi,\tau,\eta) \mapsto \bigl(\xi\al,\tau|\al|,\eta\al\bigr)$ and the
left action of $g\in G_r(\DD)$ induced by
\be \begin{pmatrix}A&b\\c&d\end{pmatrix}(\xi,\tau ,\eta) = \bigl( A
\xi+b\eta, \tau ,c\xi+d\eta\bigr)\,.\ee
Since $\tau$ is real, we need the absolute value in the middle entry of
$\bigl(\xi\al,\tau|\al|,\eta\al\bigr)$ if $\DD=\CC$ or $\HH$.
Lemma~\ref{lem-cd} ii) allows us to ignore the absolute value in the
case $\DD=\RR$.

We obtain projectively
\[ [\xi:\tau:\eta] \mapsto \bigl[ A \xi+b \eta: \tau : c\xi+d\eta\bigr]
= \bigl[ (A \xi+b \eta)(c \xi+d \eta)^{-1}:\tau/|c\xi+d\eta|:
1\bigr]\,. \]
With $\eta=1$ this gives~\eqref{actsphprj}.

To check that this agrees with the action defined for all division
algebras, we note that for $k\in K_r(\DD)$ of the form indicated
in~\eqref{Kdc} we have $c\xi+d = 0\,\xi + u$, with $|u|=1$. Hence the
action of $K$ leaves $\tau$ invariant. With the Cartan decomposition it
suffices to consider further $\am_r(t)$. With $\am_r(t)$ as in
\eqref{am-a} we get \[\tau \mapsto \frac{\tau}
{\bigl|\frac{t-t^{-1}}2\xi_0
+ \frac{t+t^{-1}}2\bigr|}\,.\]
To see that this agrees with~\eqref{tau-a} we note that
\begin{align*}\bigl|\tfrac{t-t^{-1}}2\xi_0
+ \tfrac{t+t^{-1}}2\bigr|^2 &=t^2\frac14\Bigl( (1-t^{-2})\xi_0 +
(1+t^{-2})\Bigr)
\Bigl((1-t^{-2})\overline{\xi_0} + (1+t^{-2})\Bigr)\\
&= \frac {t^2}4 \Bigl( (1-t^{-2})^2 |\xi_0|^2 +
(1-t^{-4})(\xi_0+\overline{\xi_0})
+(1+t^{-2})^2\Bigr)\,.\qedhere
\end{align*}
\end{proof}

We summarize the results in a proposition, which implies
Theorem~\ref{thm-ext}.
\begin{prop}{\rm(Sphere model space) }\label{prop-sphm}\il{sphm}{sphere
model}Let $r\geq 2$ and $\DD=\RR$, $\CC$, or $\HH$, or let $r=2$ and
$\DD=\OO$.
\begin{enumerate}
\item[i)] The action of $G_r(\DD)$ on $\sphm r (\DD)$ has three orbits:
\begin{enumerate}
\item[a)]
$\sphm r^+(\DD) = \bigl\{(\xi,\tau)\in \sphm r(\DD)\;:\;\tau>0\bigr\}$,
isomorphic to $\sy r(\DD)$,
\item[b)]
$\sphm  r^-(\DD) = \bigl\{(\xi,\tau)\in \sphm r(\DD)\;:\;\tau<0\bigr\}$,
isomorphic to $\sy r(\DD)$,
\item[c)]
$\sphm r^0(\DD) = \bigl\{(\xi,\tau)\in \sphm r(\DD)\;:\;\tau=0\bigr\}$,
isomorphic to $\partial\sy r(\DD)$,
\end{enumerate}
\item[ii)] $\sphm r (\DD)$ is isomorphic to the extension $\hsy r(\DD)$
of $\sy r(\DD)$.
\end{enumerate}
These isomorphisms are isomorphisms of analytic manifolds with an
analytic action of the group $G_r(\DD)$.
\end{prop}

\subsection{Proof of Theorem~\ref{thm-SOe}}\label{sect-SOe}
We have the inclusions
\bad \xymatrix{ \sphm r(\DD) \ar[d]^{\cong} \ar@{^{(}->}[r]& \partial
B_{r+1}(\DD) \ar@{^{(}->}[d]
\\
\hsy r(\DD)& B_{r+1}(\DD) \cup \partial B_{r+1}(\DD)
}
\ead

The action of $G_r(\DD)$ on the sphere model $\sphm r(\DD)$ is obtained
from the action on the extension $\hsy r(\DD)$ defined in
\cite[\S7.1]{ccro2}. This action on $\sphm r(\DD)$ is explicitly given
in Lemma~\ref{lem-actsphm}. The action of $G_{r+1}(\DD)$ on
$B_{r+1}(\DD) \cup \partial B_{r+1}(\DD)$ is given in
Proposition~\ref{prop-bmc}. The injective homomorphism
$\Ps_r: G_r(\DD)\rightarrow G_{r+1}(\DD)$ in \eqref{Ps} is the natural
injection corresponding to the injection of ball models induced by
$(\xi_0,\ldots,\xi_{r-1}) \mapsto(\xi_0,\ldots, \xi_{r-1},0\bigr)$.
This results in the action, and its description
\be\label{actim} \begin{pmatrix} A &b\\c&d\end{pmatrix} \, (\xi,\xi_r) =
\bigl( (A \xi+b)(c\xi+d)^{-1}, \xi_r(c\xi+d)^{-1}\bigr)\,,\ee
on $\xi=(\xi_0,\ldots,\xi_{r-1}) \in B_r(\DD)\cup \partial B_r(\DD)$,
and
$(\xi_0,\ldots,\xi_{r-1},\xi_r)\in B_{r+1}(\DD) \cup\partial B_{r+1}(\DD)$.

The injective map in i) sends $(\xi,\tau)\in \DD^r\times \RR$ to
$(\xi,\tau) \in \DD^r\times \DD$. Comparing \eqref{actsphprj} and
\eqref{actim}  we see  that 
the first components of the image agree. 
So the
comparison amounts to comparing $\tau/|c\xi+d|$ and
$\tau(c\xi+d)^{-1}$.

If $\DD=\RR$, then we get by Lemma~\ref{lem-cd}: $d>0$, and
$|c\xi| \leq \|c\|\,\|\xi\|< d$ for
$\xi\in B_r(\RR) \cup \partial B_r(\RR)$. So $|c\xi| < d$, and
$c\xi+d>0$. Hence $\tau/|c\xi+d| = \tau(c\xi+d)^{-1}$, and both actions
are given by the same formula.

In the cases $\DD=\CC$ and $\DD=\HH$ we carry out the comparison for
$\xi=0$. The question is whether $|d|=d$ for all
$g=\begin{pmatrix}A&b\\c&d\end{pmatrix} \in G_r(\DD)$. In \eqref{Kdc}
we see that $K_r(\DD) \subset G_r(\DD)$ contains elements for which
$d=u$ takes all values in $\DD_1^\ast$. At the point
$(0,1)\in \sphm r(\DD)$ the actions in
 \eqref{actsphprj} and \eqref{actim}  do not agree. This
gives the equivalence  in  the theorem.\qed\medskip

\noindent\emph{Remark. }The inclusion
$\DD^r \times \RR \subset \DD^{r+1}$ is based on the inclusion of
$\RR\subset \DD$ chosen in \S\ref{sect-dal}. Other inclusions are
possible. One can extend the proof given above to any injection
$\sphm r(\DD) \rightarrow \partial B_{r+1}(\DD)$ that has on $B_r(\DD)$
the form $\xi\mapsto \bigl( \xi,f(\xi)\bigr)$ with a continuous
function $f:B_r(\DD) \rightarrow \DD$. If $\DD\neq \RR$, such an
inclusion cannot be equivariant for the actions of $G_r(\DD)$ on
$\hsy r(\DD)$ and the action on $\partial B_{r+1}(\DD)$
via~$\Ps_r$.


{\raggedright \printbibliography }


\def\flnm{ext15-ind}

\renewcommand\il[1]{\pageref{i-#1}}
\newcommand\ind[2]{\item #1\quad\ #2}

\section*{Index}
\begin{multicols}{2}
\raggedright
\begin{trivlist}
\ind{absolute value in $\DD$}{\il{abval}}
\ind{alternative relations}{\il{altrel}}
\indexspace
\ind{ball model}{\il{bm}}
\indexspace
\ind{Cartan decomposition}{\il{Cadcp}}
\ind{classical cases}{\il{clc}}
\ind{classical groups}{\il{clgr}}
\ind{conformal transformation}{\il{conf}}
\ind{collineation}{\il{coll}}
\ind{conjugation in $\DD$}{\il{conj}}
\indexspace
\ind{division algebra}{\il{divalg}}
\indexspace
\ind{hyperbolic plane}{\il{hpl}}
\indexspace
\ind{finite line}{\il{fl}}
\ind{finite point}{\il{fnpts}}
\indexspace
\ind{inverse in $\DD$}{\il{inv}}
\ind{Iwasawa decomposition}{\il{Iwdcp}}
\indexspace
\ind{line at infinity}{\il{lai}}
\indexspace
\ind{octonions}{\il{octns}}
\indexspace
\ind{point at infinity}{\il{pinf}}
\ind{projective line}{\il{prjln}}
\ind{projective plane}{\il{prpl}}
\ind{projective space}{\il{prsp}}
\indexspace
\ind{quaternions}{\il{quad}}
\indexspace
\ind{sphere model}{ \il{sphm}}
\ind{symmetric space}{\il{symsp}}
\indexspace
\ind{triality}{\il{tri}}
\ind{triality relation}{\il{trirel}}
\ind{triality triple}{\il{trtr}}
\end{trivlist}
\end{multicols}

\section*{List of notations}\smallskip\par
\renewcommand\ind[2]{\item $#1$\quad\ #2}
\begin{multicols}{3}
\raggedright
\begin{trivlist}\footnotesize
\ind{ A_r(\DD),\; \cll A_2(\DD)}{\il{ArDD}, \il{tA2}}
\ind{\as=\dim_\RR \DD}{\il{as}}
\ind{\am_r(y),\; \cll \am_2(y)}{\il{amr}, \il{tam}}
\indexspace
\ind{\B_r(\DD)}{\il{Bm}}
\indexspace
\ind{\coll_\DD}{\il{colD}}
\ind{\cll C_2(\DD),\; C_2(\DD)}{\il{tC2DD}, \il{C2DD}}
\indexspace
\ind{\DD}{\il{DD}}
\ind{\DD_i,\;\DD^\ast_1}{\il{DDiu}}
\ind{\ds = \dim_\RR S}{\il{ds}}
\indexspace
\ind{\orgn, \;\orgn^-}{\il{orgn}}
\ind{e(j)}{\il{e()}}
\ind{e_+,\; e_-}{\il{eplm}}
\indexspace
\ind{F_{4(-20)}}{\il{F4}}
\indexspace
\ind{G_r(\DD), \; \cll G_2(\DD),\; G}{\il{GrDD}, \il{tG2D}, \il{G2O},
\il{G}}
\indexspace
\ind{\HH}{\il{quat}}
\ind{\HH^\perp}{\il{HHP}}
\ind{\hyp_\DD}{\il{hypD}}
\ind{\hypL_\DD,\;\hypP_\DD}{\il{hypDP}}
\ind{\uhp, \uhp^-}{\il{uhp}, \il{uhp1}}
\indexspace
\ind{I_{r,1}}{\il{Ir1}}
\indexspace
\ind{j:S \leftrightarrow S^-}{\il{j}}
\indexspace
\ind{ K_r(\DD),\; \cll K_2(\DD), \; K}{ \il{KrDD}, \il{tK2D}, \il{K}}
\ind{\km(\th), \;\cll \km(\th)}{\il{km}}
\indexspace
\ind{\Ln_\DD}{\il{LnDD}}
\ind{\Lie(\cdot)}{\il{Lie}}
\ind{L_a}{\il{L}}
\indexspace
\ind{M_r(\DD),\;\cll M_2(\DD)}{\il{MrDD}, \il{M}}
\indexspace
\ind{N_r(\DD)}{\il{NrDD}}
\indexspace
\ind{\OO}{\il{oct}}
\indexspace
\ind{\projj r \DD,\; \projj 2 \DD}{\il{pjrD}, \il{prjD}, \il{pr1D}}
\ind{\Pt_\DD}{\il{PtD}}
\ind{\pr_j: C_2(\DD)\rightarrow \SO(\as)}{\il{pr}}
\indexspace
\ind{ R_2(\DD)}{ \il{R2DD}}
\ind{\cll R_2(\DD)}{\il{tR2D}}
\ind{R_a}{\il{R}}
\ind{\res_h(G)}{\il{Resh}}
\indexspace
\ind{\sphm r(\DD)}{\il{smdl}}
\ind{\SO_o(r,1)}{\il{SOor1}}
\ind{\Sp(r,1)}{\il{Spr1}}
\ind{\Spin(n)}{\il{Spin}}
\ind{\SU(r,1)}{\il{SUr1}}
\ind{ \sy r(\DD), \; S}{\il{syrDD}}
\ind{S,\;S^-}{\il{S}, \il{Sm}}
\ind{\hat S}{\il{hS}}
\indexspace
\ind{\tr (x)= x+\bar x}{\il{tr}}
\indexspace
\ind{\zres_h(G)}{\il{zresh}}
\indexspace
\indexspace
\ind{\Ps_r}{\il{Ps}}
\indexspace
\indexspace
\ind{\text{subscript } o}{\il{o}}
\ind{\bar \al\text{ for }\al\in \DD}{\il{cj}}
\ind{|\al|\text{ for }\al\in \DD}{\il{av}}
\ind{\|\xi\|}{\il{||.||}}
\ind{[\xi_0:\xi_1:\cdots: \xi_{r-1}:\eta]=[\xi:\eta]}{\il{prv}}
\ind{(x,y)\text{ finite point}}{\il{fp}}
\ind{(y),\;(\infty)\text{ points at infinity}}{\il{pai}}
\ind{[u,v],\; [u] \text{ finite lines}}{\il{fls}}
\ind{[\infty]\text{ line at infinity}}{\il{li}}
\ind{\Th\mapsto \Th^\ast}{\il{Tas}}
\end{trivlist}
\end{multicols}

\end{document}